\documentclass[12pt,reqno]{amsart}
\usepackage{graphicx} 

\usepackage[margin=2.5cm]{geometry}

\usepackage{graphicx} 
\usepackage[utf8]{inputenc}
\usepackage[english]{babel}
\usepackage[T1]{fontenc}
\usepackage{amssymb}
\usepackage{mathtools}
\usepackage{amsfonts}
\usepackage{tikz}
\usepackage{tikz-cd}
\usepackage{amsmath}
\usepackage{amsthm}
\usepackage{mathrsfs}
\usepackage{changepage}
\graphicspath{{images/}}
\usepackage{fancyhdr}
\usepackage{csquotes}
\usepackage{import}
\usepackage{xifthen}
\usepackage{pdfpages}
\usepackage{transparent}
\usepackage{tikz-cd}
\usepackage{dsfont}

\usepackage[style=numeric, sortcites=true]{biblatex}
\usepackage{hyperref}
\hypersetup{
	colorlinks=true,
	linkcolor=blue,
	citecolor=blue,
	urlcolor=blue,
	pdftitle={}
}

\DeclareMathOperator{\Ima}{Im}

\newtheorem{theorem}{Theorem}  
\newtheorem{cor}[theorem]{Corollary}  

\theoremstyle{plain}
\newtheorem{thm}{Theorem}
\newtheorem{lemma}[thm]{Lemma}
\newtheorem{corollary}[thm]{Corollary}

\newtheorem{prop}[thm]{Proposition}

\theoremstyle{definition}
\newtheorem{definition}[thm]{Definition}

\newtheorem{remark}[thm]{Remark}
\newtheorem{exmp}[thm]{Example}

\numberwithin{equation}{section}
\numberwithin{thm}{section}

\usepackage{setspace}

\theoremstyle{remark} 
\newtheorem*{ack}{Acknowledgements}

\newcommand{\Spec}{\mathrm{Spec}}

\newcommand{\Lip}{\mathrm{Lip}}
\newcommand{\TestForm}{\mathrm{TestForm}}

\newcommand{\Ran}{\operatorname{Ran}}
\newcommand{\Dom}{\operatorname{Dom}}
\newcommand{\mc}{\mathrm{m\text{-}a.e.}}

\newcommand{\strong}{\operatorname{st}}
\newcommand{\weak}{\operatorname{wk}}

\title{Hodge Laplacians on Alexandrov spaces}
\author{Lewis Tadman}
\date{\today}
\address{Department of Mathematical Sciences, Durham University, United Kingdom}
\email{lewis.tadman@durham.ac.uk}
\begin{document}
\begin{abstract}
    A compact finite dimensional Alexandrov space may be regarded in two ways: first as an Alexandrov space, or secondly as a non-collapsed RCD space. In both frameworks, one may define objects such as $L^2$-forms, and subsequently a Hodge Laplacian acting on these forms. If one uses the Alexandrov space structure, then this is done via the Lipschitz manifold structure that it carries, however the RCD framework does not see this. Furthermore, one needs to make particular choices when ensuring the relevant operator is closed, which may affect the resulting object one constructs. In this paper, we prove that the choice in frameworks is inconsequential and leads to the same operator, up to unitary isomorphism. Yet, the choice of how to close the exterior derivative influences the operator, even on a closed Alexandrov space. This then differs from the closed manifold setting. We provide results linking the kernel of these operators to the topology of the Alexandrov space, prove compactness of the resolvents in all degrees, and provide upper and lower eigenvalue bounds. As an application, we are able to give a positive answer to a conjecture of Honda and Mondino in the sectional curvature setting.
\end{abstract}

\maketitle


\section{Introduction}
Differential forms on smooth Riemannian manifolds are classically defined using the smooth structure of the space. However, on singular spaces, for example an RCD space or an Alexandrov space, one does not have such a rich structure. 

For RCD spaces, Gigli developed a non-smooth differential calculus based on $L^2$-normed modules. In this framework, differential forms are constructed from the cotangent module. We write $L^2(\Lambda^kT^*X)$ for the space of $L^2$ $k$-forms via the RCD construction. The exterior derivative is defined through a weak integration-by-parts identity and subsequently the relevant Sobolev and Hodge domains are constructed by closing test forms with respect to the respective graph norms, see for example \cite{Gigli-NSDGATP-18, Gigli_Diff_structure_of_met_meaus_space_12, Gigli_lectures_20}. 

Alternatively, due to the structure of an Alexandrov space, one can use the open, dense Lipschitz manifold that it contains \cite{Otsu_Shioya_Riemm_structure_AlexSpaces_94, DC-Strucuture}, and we write $\Omega^k_{L^2}(X)$ for the space of $L^2$ $k$-forms on this Lipschitz manifold. The study of $L^2$ forms on Lipschitz manifolds has been of much interest \cite{Sullivan-79, Hodge_on_Lip_mfds_Teleman_83}. This approach was developed by Lott \cite{Lott_eigenvalues_18}.

There are multiple choices one can make to define the $k$-form Hodge Laplacian, either in the setup on compact RCD spaces or on compact Alexandrov spaces. In particular, one must choose how to extend the exterior derivative to a closed operator. Classically, this is done in one of two ways: via sequences, which we will refer to as a \emph{strong extension},  or by a weak Stokes identity, which we will call the \emph{weak extension}; see Section~\ref{Section: Prelim}. The adjectives \emph{strong} and \emph{weak} describe the method by which the domain is defined: graph-norm approximation in the strong case and a weak Stokes identity in the weak case. They are not intended as synonyms for the classical minimal and maximal extensions, whose relationship with these domains depends on the chosen initial test class; see Example \ref{Example: min/max weak/strong}. If one only considers these two options then, a priori, one obtains two different theories. After extending the exterior derivative, one has a Hilbert complex, and can define an abstract Laplacian on $k$-forms. We shall denote $\Delta_{\ell,k}^{abs,\strong}$ as the \textit{strong abstract Hodge Laplacian on $k$-forms} via the strong extension coming from the theory $\ell\in\{G,L\}$ for the RCD or the Alexandrov framework respectively. We shall denote $\Delta_{L,k}^{abs,\weak}$ as the \textit{weak abstract Hodge Laplacian} on $k$-forms via the weak extension using the Alexandrov setup.

From the work of Petrunin \cite{Petrunin_11} and Zhang--Zhu \cite{Zhang_Zhu_10}, it is known that finite-dimensional Alexandrov spaces equipped with the Hausdorff measure are RCD. A natural question is whether the theories of Gigli and Lott agree in the setting of compact Alexandrov spaces. The latter theory explicitly uses the Lipschitz manifold an Alexandrov space contains, yet the former does not need such a rich structure to construct these objects. The following theorem answers that question.

\begin{theorem}\label{Theorem: Equivillence of full abstract hodge laplacians}
    Let $(X,d)$ be a compact $n$-dimensional Alexandrov space. Then, for every $k=0,...,n$, there is a unitary isomorphism $I_k \colon L^2(\Lambda^kT^*X)\rightarrow \Omega_{L^2}^k(X)$ such that,
$$
I_k\Delta_{G,k}^{abs,\strong} = \Delta_{L,k}^{abs,\strong} I_{k},
$$
with $I_k\operatorname{Dom}(\Delta^{\mathrm{abs,\strong}}_{G,k})=\operatorname{Dom}(\Delta^{\mathrm{abs,\strong}}_{L,k})$.
\end{theorem}

In \cite{Lott_eigenvalues_18}, Lott studied the quotient Laplacian $\Delta_{L,k}^{q,\weak}$ (see Definition~\ref{Defintion: Lott weak quotient Laplacian}) rather than the full abstract Hodge Laplacian $\Delta_{L,k}^{abs,\weak}$. One of Lott's insights was that one can study the quotient Laplacians and then transfer information about these operators to understand the abstract Hodge Laplacian \cite[10]{Lott_eigenvalues_18}. We prove an analogous statement to Theorem~\ref{Theorem: Equivillence of full abstract hodge laplacians}, for the quotient Laplacians; see Theorem~\ref{Theorem: Equivillence of quotient Laplacians}. 

For a closed Riemannian manifold, the strong and weak extensions coincide \cite{Gaffney-54}. However, for a closed Alexandrov space, this is not necessarily the case, see Theorem~\ref{Theorem: susp CP^2}. These frameworks, however, are intimately related via the Hodge star map. This map identifies the adjoint of the strong differential with the weak differential in the complementary degree, and vice versa. Before stating our next theorem, we note that all the subsequent statements are written in the orientable setting, possibly with boundary. In the non-orientable setting, we assume that space is without boundary, and the statements may involve twisted coefficients; see Section \ref{Paragraph: Orientation convension} and Remark~\ref{Remark: Hodge star twists}.

\begin{theorem}[Hodge Star]\label{Theorem: Hodge Star}
    Let $(X,d)$ be a compact, $n$-dimensional Alexandrov space, and $X^*\subset X$ be the Lipschitz manifold part of $X$. For $0\leq k \leq n-1$, the Hodge star on $X^*$ induces a unitary map
    $
*_{k+1} \colon \Omega_{L^2}^{k+1}(X) \rightarrow \Omega_{L^2}^{n-k-1}(X)
    $
    such that $*_{k+1}\operatorname{Dom} \bigl((d^{\strong}_{L,k})^*\bigr) = \operatorname{Dom} \bigl(d^{\weak}_{L,n-k-1 }\bigr)$. On this domain, $(d_{L,k}^{\strong})^* = (-1)^{k+1}*_k^{-1} d_{L,n-k-1}^{\weak}*_{k+1}$.
\end{theorem}
We next relate harmonic forms to the topology of $X$.
Alattar \cite{Mohammad-Alattar} and Lebedeva
\cite{Lebedeva2026} have each obtained a proof of
Perelman's bi-Lipschitz stability conjecture.
In particular, the local bi-Lipschitz cone structure
ensures that every compact $n$-dimensional Alexandrov
space belongs to the class $\mathcal C_n$ introduced
by Lott, see \cite[Section~12.2]{Lebedeva2026}.
Consequently, Lott's results concerning the kernel
and compactness of the resolvent of the weak quotient
Laplacian \cite[Theorem~1.16]{Lott_eigenvalues_18}
apply in this setting. Combining these results with
Theorem~\ref{Theorem: Hodge Star}, we obtain the
following statement.
\begin{theorem}
\label{Theorem: intersection-homology Hodge theorem}
Let $(X,d)$ be a compact $n$-dimensional Alexandrov space, and let $\bar p$ denote the upper middle perversity given by $\bar{p}(0)=0$ and $\bar{p}(j)=\left\lfloor \frac{j-1}{2}\right\rfloor$ for $j\geq 1$. Then, for every $k=0,\ldots,n$, there are isomorphisms
\begin{align*}
\ker\Delta^{\mathrm{abs,st}}_{G,k}
&\cong\ker\Delta^{\mathrm{abs,st}}_{L,k}
\cong\ker\Delta^{q,\mathrm{st}}_{L,k}
\cong\ker\Delta^{q,\mathrm{st}}_{G,k} \\
&\cong IH^{\mathrm{GM},\bar p}_k(X;\mathbb R).
\end{align*}
\end{theorem}
Combining the preceding theorem with Perelman's stability theorem \cite{Perelman-SCBB_2_94, Kapovitch-07}, or more recently the Lipschitz version \cite{Mohammad-Alattar, Lebedeva2026}, we observe that for convergent sequences of compact Alexandrov spaces with a uniform lower curvature bound, uniform upper diameter bound, and uniform positive lower volume bound, the number of zero eigenvalues stabilises. 

\begin{cor}
\label{cor: kernel-stability}
Let $\{(X_i,d_i)\}_{i\in\mathbb N}$ be a sequence of compact $n$-dimensional Alexandrov spaces with curvature bounded below by $\kappa$, and suppose that $(X_i,d_i)$ converges in the Gromov--Hausdorff topology to a compact $n$-dimensional Alexandrov space $(X,d)$. Then, for every $k=0,\ldots,n$, every $\ell\in\{G,L\}$, and all sufficiently large $i$,
\begin{align*}
\dim\ker\Delta^{\mathrm{abs,st}}_{\ell,k}(X_i)
&=\dim\ker\Delta^{\mathrm{abs,st}}_{\ell,k}(X).
\end{align*}
\end{cor}

A further enquiry is whether these operators have a discrete spectrum on a compact Alexandrov space. This is the case for the Hodge Laplacian on compact Riemannian manifolds, in each degree  \cite{Gilkley-95}. On compact RCD/Alexandrov spaces, for $\Delta_{G,k}^{abs,\strong}$, this is known for $k=0$ \cite{Ambrosio_Honda_Portegies_Tewodrose_21, sob_lap_heat_alex_01}. Combining Theorem~\ref{Theorem: Equivillence of full abstract hodge laplacians}, Theorem~\ref{Theorem: Equivillence of quotient Laplacians}, and Theorem~\ref{Theorem: Hodge Star} with the work of Lott, we prove the following statement.

\begin{theorem}\label{Theorem: Discrete spectrum for abstract Laplacian}
    Let $(X,d)$ be a compact $n$-dimensional Alexandrov space. Then for every $k\in\{0,...,n\}$, both $\Delta^{abs,\strong}_{G,k}$ and $\Delta^{abs,\strong}_{L,k}$ have a discrete spectrum.
\end{theorem}

Combining Theorem~\ref{Theorem: Discrete spectrum for abstract Laplacian} with Corollary \ref{Cor: corrospondence between weak and strong in complementary degrees}, we obtain the following immediate consequence.

\begin{cor}
    Let $(X,d)$ be a compact $n$-dimensional Alexandrov space. Then for every $k\in\{0,...,n\}$, $\Delta^{abs,\weak}_{L,k}$ has a discrete spectrum.
\end{cor}

All of the statements above concern the strong and weak abstract Hodge Laplacian. One can define the Hodge Laplacian on a smaller domain, as in \cite[Section 6.4]{Gigli_lectures_20}, imitating the Sobolev space on $k$-forms on smooth spaces. We shall denote the Hodge Laplacian on $k$-forms, generated by this smaller domain, by $\Delta_{H,k}$. This operator has been of much interest \cite{Braun-22, Gigli_lectures_20, Honda_Spec_Ricci_17, Honda-Zhu-25}. For a compact Alexandrov space $(X^n,d)$, in fact for a compact RCD$(K,n)$ space, the spectrum of $\Delta_{H,k}$ is known to be discrete in degrees $k=0,1$ \cite{Braun-22, Honda-Zhu-25, sob_lap_heat_alex_01}. From Theorem~\ref{Theorem: Discrete spectrum for abstract Laplacian}, we obtain the following corollary.

\begin{cor}\label{Corollary: Discrete spectrum for Laplacian}
    Let $(X,d)$ be a compact $n$-dimensional Alexandrov space. Then for every $k\in\{0,...,n\}$, $\Delta_{H,k}$ has a discrete spectrum.
\end{cor}
The preceding corollary follows immediately from Theorem~\ref{Theorem: Discrete spectrum for abstract Laplacian}, using the inclusion of the form domain of $\Delta_{H,k}$ into the form domain of $\Delta_{G,k}^{abs,\strong}$. This fact, together with Corollary~\ref{cor: kernel-stability}, provides an affirmative answer to a conjecture of Honda and Mondino, in the setting of a uniform lower sectional curvature bound \cite[Conjecture 5.1]{Mondino-Honda-26}.

\begin{cor}\label{Corollary: Honda-Mondino Conjecture 5.1 under lsc}
    Let $(M_i,g_i)\rightarrow_{GH}(X,d)$ be a non-collapsed sequence of closed Riemannian $n$-manifolds, with a uniform lower sectional curvature bound $\kappa$. Then for sufficiently large $i$,  
    $$
b_1(M_i)=b_1(X)=b_{H,1}(X),
    $$
    where $b_{H,1}(X)$ is the dimension of the space of harmonic $1$-forms in the sense of Gigli \cite{Gigli-NSDGATP-18,Gigli_lectures_20}. That is, $b_{H,1}(X) = \dim \ker \Delta_{H,1}(X)$. 
\end{cor}

Appealing to Corollary~\ref{Corollary: Honda-Mondino Conjecture 5.1 under lsc}, one can prove a rigidity statement. Similar rigidity statements are abound in Riemannian and singular geometry \cite{Petersen-Sprouse-01, Colding-Ricci-volume-convergence-97, Cheeger-Colding-RCBBI-97, Gigli-Rigoni-18, Bochner-46, Mondino-Wei-19, Mondello-Mondino-Perales-22, Yamaguchi-1991,Carron-Mondello-Tewdrose-23}. The author would like to thank Shouhei Honda for suggesting the nature of the following statement. In the following statement, we write $\mu_j(A)$ for the $j$-th eigenvalue of an operator $A$ counted with multiplicity and including zero eigenvalues.

\begin{cor}\label{Cor: torus rigidity}
    Fix $n\geq 2$ and $D,v >0$. For every $\epsilon>0$, there exists a $\delta=\delta(n,D,v,\epsilon)>0$, such that if a closed Riemannian $n$-manifold $(M,g)$ has diameter bounded above by $D$, volume bounded below by $v$, sectional curvature bounded below by $-\delta$ and $\mu_n(\Delta_{H,1}) < \delta$, then 
    \begin{enumerate}
        \item[(1)] $b_1(M) =n$,
        \item[(2)] $M$ is diffeomorphic to a $n$-torus $\mathbb{T}$,
        \item[(3)] There is a flat $n$-torus $(\mathbb{T},g_0)$ such that 
        $$
d_{GH}((\mathbb{T},g_0), (M,g)) < \epsilon.
        $$
    \end{enumerate}
\end{cor}

Bounding the $j$-th eigenvalue of an operator with discrete spectrum has been a problem of much interest \cite{Cheng-1975, Colbois-Courtois-90, Dodziuk-82, Honda_Spec_Ricci_17, Mondino-Honda-26, Honda-Mondino-25, sob_lap_heat_alex_01, Lott_eigenvalues_18}.
In particular, one would like to obtain a spectral gap for the first positive eigenvalue. Corollary~\ref{Corollary: Honda-Mondino Conjecture 5.1 under lsc} provides a spectral gap statement for the class of closed Riemannian manifolds with a uniform lower sectional curvature, volume bound and a uniform upper diameter bound, see Corollary~\ref{Corollary: Honda-Mondino Conjecture 2.6 under lsc}.

The following result is concerned with a spectral gap of top degree forms. For an analogous result for a smooth closed Riemannian manifold, with a lower Ricci curvature bound and upper diameter bound, see \cite[Proposition 2.1]{Mondino-Honda-26}. We write $\lambda_j(A)$ for the $j$-th positive eigenvalue of $A$, counted with multiplicity.

\begin{cor}\label{Cor: Spectral gap for top forms}
    Let $(X,d)$ be a closed, connected $n$-dimensional Alexandrov space, with curvature bounded below by $\kappa$, and diameter bounded above by $D$. Then there exists a constant $c(n,\kappa,D)$ such that the first non-zero eigenvalue of the respective Laplacians satisfies
    $$
    0 < c(n,\kappa,D) \leq \lambda_{1}(\Delta_{G,n}^{abs,\strong}) =\lambda_{1}(\Delta_{L,n}^{abs,\strong}) = \lambda_{1}(\Delta_{L,n}^{abs,\weak}).
    $$
Moreover, we have
\[
  0<c(n,\kappa,D)\leq \mu_2(\Delta_{H,n}).
\]
\end{cor}

We now concern ourselves with bounding the eigenvalues of the strong and weak abstract Hodge Laplacian considered above. As mentioned previously, typically, one can make one of two choices when extending the exterior derivative to a closed operator. In \cite{Lott_eigenvalues_18}, Lott deals with the weak extension and proved a similar statement to the following theorem for the weak quotient Laplacian, arising from the Alexandrov framework. We provide the same bounds for the strong quotient Laplacian, and extend these bounds to both the strong and weak abstract Hodge Laplacian. 

\begin{theorem}\label{Theorem: Eigenvalue bounds}
    Let $(X,d)$ be a compact, connected, $n$-dimensional Alexandrov space of curvature bounded below by $\kappa$, volume bounded below by $v>0$, and diameter bounded above by $1$. Then there exists a constant $C(n,\kappa,v)<\infty$, such that for any $k=0,...,n$, and $j\in \mathbb{N}$, we have 
    $$
\lambda_{j}(\Delta_{L,k}^{abs,\strong}) =\lambda_{j}(\Delta_{G,k}^{abs,\strong})  \leq 
C(n,\kappa,v)j^{\frac{2}{n}} \ \ \mathrm{ and } \ \ \lambda_{j}(\Delta_{L,k}^{abs,\weak}) \leq 
C(n,\kappa,v)j^{\frac{2}{n}}.
    $$
\end{theorem}

The paper is organised in the following way. Section 2 discusses the frameworks in both the RCD and Alexandrov setting, following \cite{Gigli_lectures_20} and \cite{Lott_eigenvalues_18} respectively. Section 3 proves Theorem~\ref{Theorem: Equivillence of full abstract hodge laplacians}. Section 4 studies the Hodge star operation, Theorem~\ref{Theorem: Hodge Star}, and the relationship between the weak and strong theories, namely Theorem~\ref{Theorem: intersection-homology Hodge theorem} and Corollary~\ref{cor: kernel-stability}. Section 5 proves the discreteness of spectra, Theorem~\ref{Theorem: Discrete spectrum for abstract Laplacian} and Corollary~\ref{Corollary: Discrete spectrum for Laplacian}. Section 6 proves the eigenvalue bounds and Betti number stability stated above, Theorem~\ref{Theorem: Eigenvalue bounds} and Corollaries~\ref{Cor: Spectral gap for top forms} and \ref{Corollary: Honda-Mondino Conjecture 5.1 under lsc}.

\begin{ack}
    The author would like to thank Fernando Galaz-Garc\'ia and Martin Kerin for their advice, discussions and feedback. They would also like to thank Mohammad Alattar and Dan Disney for the helpful conversations and comments on this work. The author would further like to thank Shouhei Honda for their comments and in particular, for suggesting Corollary~\ref{Cor: torus rigidity}. 

    This work was carried out while the author was a participant in the Dual Trimester Program Geometric Statistics: Theory, Application, and Computation at the Hausdorff Research Institute for Mathematics (HIM), University of Bonn, funded by the Deutsche Forschungsgemeinschaft (DFG, German Research Foundation) under Germany's Excellence Strategy -- EXC-2047/2 -- 390685813. The author thanks HIM for its hospitality and excellent working conditions.

    The author acknowledges the support of COST Action CA24122 (mSPACE), supported by COST (European Cooperation in Science and Technology).

    An earlier version of this paper was circulated privately in early November 2026.
\end{ack}


\section{Preliminaries: Gigli and Lott}\label{Section: Prelim}
There are currently two different perspectives on differential forms on Alexandrov spaces. One comes from the RCD setting \cite{Gigli_lectures_20} and the other uses the dense Lipschitz manifold that an Alexandrov space contains \cite{Lott_eigenvalues_18}. In this section, we outline both of these approaches, and define all the necessary objects for the remainder of the paper. As we are working with $L^2$ forms, after one applies the exterior derivative, the resulting form may not be $L^2$; for example take $f(x)=x^{-\frac{1}{4}}$ on $[0,1]$, $f\in L^2(0,1)$ but $df \notin L^2$. One thus has a choice when attempting to close the extension of the differential. One may choose to extend via sequences, which we will name the \emph{strong extension,} or via a weak Stokes theorem identity, which we will call the \emph{weak extension}. Note that when defining the quotient quadratic forms, it follows that the quadratic forms are closed, as the respective exterior derivatives are closed, see \cite[Section 2.3]{Lott_eigenvalues_18}.

\subsection{RCD Construction} We assume that the reader is familiar with the basic concepts surrounding non-smooth differential geometry, for example see \cite{Gigli-NSDGATP-18, Gigli_lectures_20, Zhu-Thesis}. 
Let $(X,d,m)$ be a compact $\operatorname{RCD}(K,n)$ space. For each $k\geq0$, let $L^2(\Lambda^kT^*X)$
denote the space of $L^2$ $k$-forms on $X$ in the sense of Gigli \cite{Gigli_lectures_20}. In the setting of a compact $n$-dimensional Alexandrov space, we set $L^2(\Lambda^{-1}T^*X) =L^2(\Lambda^{n+1}T^*X)= 0$. Let $\operatorname{TestForm}^k(X)$ denote the space of test $k$-forms.

Gigli defines a weak exterior derivative on the space $
W^{1,2}_d(\Lambda^kT^*X)\subset L^2(\Lambda^kT^*X)$,  $\omega\in W^{1,2}_d(\Lambda^kT^*X)$ if there exists
$\eta\in L^2(\Lambda^{k+1}T^*X)$ such that $\eta$ is the weak exterior derivative of $\omega$, via the weak Stokes equation, see \cite[Definition 6.4.2]{Gigli_lectures_20}. In this case one writes $d\omega:=\eta$. The operator
$$
d\colon W^{1,2}_d(\Lambda^kT^*X)\subset L^2(\Lambda^kT^*X)
\rightarrow L^2(\Lambda^{k+1}T^*X)
$$
is closed and we equip $W^{1,2}_d(\Lambda^kT^*X)$ with the norm $
\|\omega\|_{W^{1,2}_d}^2 := \|\omega\|_{L^2}^2 + \|d\omega\|_{L^2}^2$.

The strong exterior domain is defined by closing test forms in the graph norm
of $d$. Namely,
$$
H^{1,2}_d(\Lambda^kT^*X)
:=
\overline{\operatorname{TestForm}^k(X)}^{\,W^{1,2}_d}.
$$

\begin{definition}
For $k=0,...,n$, define
$$
d^{\strong}_{G,k}\colon
\operatorname{Dom}(d^{\strong}_{G,k})
\subset
L^2(\Lambda^kT^*X)
\rightarrow
L^2(\Lambda^{k+1}T^*X)
$$
by $d^{\strong}_{G,k} \omega:=d\omega$, where $\operatorname{Dom}(d^{\strong}_{G,k}) := H^{1,2}_d(\Lambda^kT^*X)$. We set $d^{\strong}_{G,-1}=0$, and $d^{\strong}_{G,n}=0$.
\end{definition}

Since $d$ is closed and $d^2=0$ on test forms, the identity passes to the graph closure and one obtains $d^{\strong}_{G,k+1} d^{\strong}_{G,k}=0$ \cite[Section 6.4]{Gigli_lectures_20}; moreover, if $w\in H_d^{1,2}(\Lambda^kT^*X)$ then $dw \in H_d^{1,2}(\Lambda^{k+1}T^*X)$ \cite[Proposition 6.4.5]{Gigli_lectures_20}. Thus one obtains the Hilbert complex
$$
0
\rightarrow
L^2(X)
\xrightarrow{d^{\strong}_{G,0}}
L^2(T^*X)
\xrightarrow{d^{\strong}_{G,1}}
L^2(\Lambda^2T^*X)
\xrightarrow{d^{\strong}_{G,2}}
\cdots
\xrightarrow{d^{\strong}_{G,n-1}}
L^2(\Lambda^nT^*X)
\rightarrow
0.
$$

For $k=0,...,n$, define $(d^{\strong}_{G,k-1})^*$ to be the Hilbert-space adjoint, with the convention $(d^{\strong}_{G,-1})^*=0.$ Following \cite{Bruning_Lesch_92}, we can define the following object, which we will call the \textit{Gigli strong abstract Hodge Laplacian}.

\begin{definition}
The \emph{strong abstract Hodge form} in degree $k$ is
$$
Q^{\mathrm{abs},\strong}_{G,k}(\omega)
:=
\|d^{\strong}_{G,k}\omega\|_{L^2(\Lambda^{k+1}T^*X)}^2
+
\|(d^{\strong}_{G,k-1})^*\omega\|_{L^2(\Lambda^{k-1}T^*X)}^2,
$$
with form domain
\begin{align*}
\operatorname{Dom}(Q^{\mathrm{abs},\strong}_{G,k})
&= \Dom\left(d_{G,k}^{\strong}\right)\cap
\operatorname{Dom}\big((d^{\strong}_{G,k-1})^*\big), \\
&= H^{1,2}_d(\Lambda^kT^*X)
\cap
\operatorname{Dom}\big((d^{\strong}_{G,k-1})^*\big).
\end{align*}
The associated non-negative self-adjoint operator, called the \textit{Gigli strong abstract Hodge Laplacian}, is denoted by $ \Delta^{\mathrm{abs},\strong}_{G,k}.$
\end{definition}

We now recall Gigli's Hodge Laplacian, as defined in \cite{Gigli-NSDGATP-18, Gigli_lectures_20}. This operator is associated to the same
formal energy expression as the strong abstract Hodge Laplacian, but with form domain given by the test-form closure $ H^{1,2}_H(\Lambda^kT^*X)$.

Define
$$
W^{1,2}_H(\Lambda^kT^*X)
:=
W^{1,2}_d(\Lambda^kT^*X)
\cap
\operatorname{Dom}\big((d^{\strong}_{G,k-1})^*\big),
$$
equipped with the norm
$$
\|\omega\|_{W^{1,2}_H}^2
:=
\|\omega\|_{L^2(\Lambda^kT^*X)}^2
+
\|d\omega\|_{L^2(\Lambda^{k+1}T^*X)}^2
+
\|(d^{\strong}_{G,k-1})^*\omega\|_{L^2(\Lambda^{k-1}T^*X)}^2.
$$
Further define $H^{1,2}_H(\Lambda^kT^*X) := \overline{\operatorname{TestForm}^k(X)}^{\,W^{1,2}_H}$.

Convergence in $W^{1,2}_H$ implies convergence in $W^{1,2}_d$, thus $H^{1,2}_H(\Lambda^kT^*X) \subseteq H^{1,2}_d(\Lambda^kT^*X)$. Hence $d^{\strong}_{G,k}\omega$ is well defined for every $\omega\in H^{1,2}_H(\Lambda^kT^*X)$.

\begin{definition}
The \emph{Gigli Hodge form} in degree $k$ is the quadratic form
$$
Q_{G,k}(\omega)
:=
\|d^{\strong}_{G,k}\omega\|_{L^2(\Lambda^{k+1}T^*X)}^2
+
\|(d^{\strong}_{G,k-1})^*\omega\|_{L^2(\Lambda^{k-1}T^*X)}^2,
$$
with form domain $\operatorname{Dom}(Q_{G,k}) := H^{1,2}_H(\Lambda^kT^*X)$. The associated non-negative self-adjoint operator, called \textit{Gigli's Hodge Laplacian}, is denoted by $\Delta_{H,k}$.
\end{definition}

\begin{remark}
    One should note that, without an additional argument, it is not automatic that $H_H^{1,2}(\Lambda^kT^*X) = H^{1,2}_d(\Lambda^kT^*X) \cap \operatorname{Dom}\big((d^{\strong}_{G,k-1})^*\big)$.
\end{remark}
Throughout this paper, one of the main observations we use, mentioned by Lott \cite[Section 2.3]{Lott_eigenvalues_18}, is that one can work with the following \textit{quotient Laplacian}. The quotient Laplacian is well adapted to the Hilbert-complex structure and will be used to study the strong abstract Hodge Laplacian. Consequences for Gigli’s Hodge Laplacian follow separately from the relation between the abstract form domain and $H_H^{1,2}(\Lambda^kT^*X)$. The construction follows Lott's quotient construction.

Define the quotient Hilbert space
$$
L^2(\Lambda^kT^*X)/
\overline{\operatorname{Im}(d^{\strong}_{G,k-1})}^{\,L^2(\Lambda^kT^*X)}.
$$
For $\omega\in L^2(\Lambda^kT^*X)$, write its equivalence class as $[\omega]$.

\begin{definition}
The closed \emph{strong quotient form} in degree $k$ is
$$
Q^{\mathrm q,\strong}_{G,k}([\omega])
:=
\|d^{\strong}_{G,k}\omega\|_{L^2(\Lambda^{k+1}T^*X)}^2,
$$
with form domain $\operatorname{Dom}(Q^{\mathrm q,\strong}_{G,k}) :=
H^{1,2}_d(\Lambda^kT^*X)/\overline{\operatorname{Im}(d^{\strong}_{G,k-1})}$, where the closure is taken with respect to the $L^2(\Lambda^kT^*X)$ norm. The associated non-negative self-adjoint operator, called \textit{Gigli's strong quotient Laplacian}, is denoted by $\Delta^{\mathrm q,\strong}_{G,k}$.
\end{definition}

\subsection{Alexandrov Framework} \label{Subsection: Prelim-Lott}
Throughout, let $(X,d)$ be a $n$-dimensional compact Alexandrov space equipped with the Hausdorff measure $\mathcal{H}^n$. There exists a full-measure open set $X^*\subset X$, with a Lipschitz manifold structure \cite{BGP_SCBB_1_92, Otsu_Shioya_Riemm_structure_AlexSpaces_94}. One may define a measurable Riemannian metric $g$ on $X^*$ that induces the original distance $d$ on $X^*$ and $\mathcal{H}^n= \mathrm{dvol}_g\bigr|_{X^*}$ \cite{Otsu_Shioya_Riemm_structure_AlexSpaces_94}.

For $k=0,...,n$, let $\Omega^k_{L^2}(X)$
denote the Hilbert space of $L^2$ $k$-forms on $X^*$. We use the convention $\Omega^{-1}_{L^2}(X)=\Omega^{n+1}_{L^2}(X)=0.$ Lott defines $\Omega^k_{\operatorname{Lip}}(X)$ to be the space generated by expressions of the form $f_0\,df_1\cdots df_k$, with $f_0,...,f_k\in\operatorname{Lip}(X)$. These forms are viewed as locally $L^\infty$ forms on $X^*$; further, one may define a homomorphism $\rho$ from $\Omega_{\Lip}^k(X)$ to the locally $L^\infty$ differential forms on $X^*$. For more details see \cite[Section 2.1]{Lott_eigenvalues_18}. In this paper, we will be concerned with the following two methods: the strong extension and the weak extension. In \cite[p.4]{Lott_eigenvalues_18}, the author makes an extra assumption that finite-dimensional Alexandrov spaces are locally bi-Lipschitz equivalent to cones. This hypothesis is now known to hold for all compact
Alexandrov spaces \cite{Mohammad-Alattar, Lebedeva2026}.

\textbf{Orientation convention.} \label{Paragraph: Orientation convension} Let $\mathcal{O}$ denote the orientation line bundle of $X^*$. If $X^*$ is orientable, we fix an orientation and identify $\mathcal{O}$ with the trivial line bundle. If $X^*$ is non-orientable, then we restrict to the case when $X$ is boundaryless and, following Lott \cite[Section 2.1]{Lott_eigenvalues_18}, work equivariantly on the orientation double cover $\pi\colon\widehat X\rightarrow X$ \cite{Harvey_Searle_orientation_17}. For $E\in\{\mathbb R,\mathcal O\}$, we write $\Omega_{L^2}^k(X;E)$ for the Hilbert space of $L^2$ $k$-forms with coefficients in $E$, where $\mathbb{R}$ denotes the trivial line bundle. 

Let $\tau$ denote the deck involution. The pull-back identifies ordinary forms on $X^*$ with the forms $\omega$ on $\widehat{X}^*$ satisfying $\tau^*\omega=\omega$, and identifies $\mathcal{O}$-valued forms on $X^*$ with the forms $\omega$ on $\widehat{X}^*$ satisfying $\tau^*\omega=-\omega$. Since $\tau$ is an isometry and pull-back commutes with the exterior derivative, the strong and weak exterior derivatives, their adjoints, and the associated quotient and abstract Hodge Laplacians preserve the invariant and anti-invariant subspaces. Consequently, the subsequent arguments may be carried out on the oriented cover and then restricted to the appropriate invariant or anti-invariant subspace. As in \cite{Lott_eigenvalues_18}, we therefore write the statements and proofs throughout in the oriented setting; the non-orientable boundaryless case is understood $\mathbb{Z}_2$-equivariantly on $\widehat X$, unless stated otherwise.

\subsubsection{Lott's strong exterior complex}  The following approach is briefly mentioned in \cite[Remark 2.29]{Lott_eigenvalues_18}. On $\Omega_{\mathrm{Lip}}^k(X)$, we consider the usual
exterior differential, defined by
$$
d(f_0\,df_1\wedge\cdots\wedge df_k)
:=df_0\wedge df_1\wedge\cdots\wedge df_k,
$$
and extended linearly. This is understood in the
distributional sense on $X^*$, and satisfies
$d^2=0$. As in \cite[Section 2.1]{Lott_eigenvalues_18}, we suppress the homomorphism $\rho$ and regard
these forms and their differentials as elements
of the corresponding $L^2$ spaces.

\begin{definition}
For $k=0,...,n-1$, a form $\omega\in\Omega^k_{L^2}(X)$ belongs to
$\operatorname{Dom}(d^{\strong}_{L,k})$ if there exist forms
$\omega_j\in\Omega^k_{\operatorname{Lip}}(X)$ and a form
$\eta\in\Omega^{k+1}_{L^2}(X)$ such that $\omega_j\rightarrow\omega$ in $\Omega^k_{L^2}(X)$, and $d\omega_j\rightarrow\eta$ in 
$\Omega^{k+1}_{L^2}(X)$. In this case we define $d^{\strong}_{L,k}\omega:=\eta$. Set $d^{\strong}_{L,-1}=0, \ 
d^{\strong}_{L,n}=0.$
\end{definition}
Equivalently,
$$
\operatorname{Dom}(d^{\strong}_{L,k})
=
\overline{\Omega^k_{\operatorname{Lip}}(X)}
^{\,\|\cdot\|_{L^2}+\|d(\cdot)\|_{L^2}}.
$$
As we are taking a graph closure, $d^{\strong}_{L,k}$ is closed \cite[Remark 2.29]{Lott_eigenvalues_18}. Since $d^2=0$ on Lipschitz forms, the identity passes to the graph closure, therefore $d^{\strong}_{L,k+1}d^{\strong}_{L,k}=0$.
Hence one obtains a Hilbert complex
$$
0
\rightarrow
\Omega^0_{L^2}(X)
\xrightarrow{d^{\strong}_{L,0}}
\Omega^1_{L^2}(X)
\xrightarrow{d^{\strong}_{L,1}}
\Omega^2_{L^2}(X)
\xrightarrow{d^{\strong}_{L,2}}
\cdots
\xrightarrow{d^{\strong}_{L,n-1}}
\Omega^n_{L^2}(X)
\rightarrow
0.
$$
For $k=0,...,n$, define $(d^{\strong}_{L,k-1})^*$ as the Hilbert-space adjoint, with the convention $
(d^{\strong}_{L,-1})^*=0$.

\begin{definition}
The strong abstract Hodge form in degree $k$ is
$$
Q^{\mathrm{abs},\strong}_{L,k}(\omega)
:=
\|d^{\strong}_{L,k}\omega\|_{\Omega^{k+1}_{L^2}(X)}^2
+
\|(d^{\strong}_{L,k-1})^*\omega\|_{\Omega^{k-1}_{L^2}(X)}^2,
$$
with form domain
$\operatorname{Dom}(Q^{\mathrm{abs},\strong}_{L,k}) = \operatorname{Dom}(d^{\strong}_{L,k}) \cap \operatorname{Dom}\big((d^{\strong}_{L,k-1})^*\big)$.
The associated non-negative self-adjoint operator, called \textit{Lott's strong abstract Hodge Laplacian}, is denoted by $\Delta^{\mathrm{abs},\strong}_{L,k}$.
\end{definition}
Define the \textit{strong quotient Hilbert space in degree $k$} as
$$
\Omega^k_{L^2}(X)/
\overline{\operatorname{Im}(d^{\strong}_{L,k-1})} \ ,
$$
with the closure taken in the norm of $\Omega^k_{L^2}(X)$. For $\omega\in\Omega^k_{L^2}(X)$, write its quotient class as $[\omega]$.

\begin{definition}\label{Defintion: Lott quotient strong Laplacian}
The closed \textit{strong quotient form in degree $k$} is
$$
Q^{\mathrm q,\strong}_{L,k}([\omega])
:=
\|d^{\strong}_{L,k}\omega\|_{\Omega^{k+1}_{L^2}(X)}^2,
$$
with form domain
$\operatorname{Dom}(Q^{\mathrm q,\strong}_{L,k}) :=\operatorname{Dom}(d^{\strong}_{L,k})/ \overline{\operatorname{Im}(d^{\strong}_{L,k-1})}$. The associated non-negative self-adjoint operator, called \textit{Lott's strong quotient Laplacian}, is denoted by $\Delta^{\mathrm q,\strong}_{L,k}$.
\end{definition}

\subsubsection{Lott's weak exterior complex} We now turn our attention to the weak extension setup. We will give the definitions and some results in this setting. For more details, see \cite[Section 2]{Lott_eigenvalues_18}.

\begin{definition}
Let $k=0,\ldots,n-1$. A form $\omega\in\Omega^k_{L^2}(X)$ belongs to $\operatorname{Dom}(d^{\weak}_{L,k})$ if there exists a form $\eta\in\Omega^{k+1}_{L^2}(X)$ such that, for every twisted Lipschitz test form $\phi\in\Omega^{n-k-1}_{\operatorname{Lip}}(X;O),$ one has the weak Stokes identity
$$
\int_{X^*}
\left(
d\phi\wedge\omega
+
(-1)^{n-k-1}\phi\wedge\eta
\right)
=0.
$$
In this case $\eta$ is uniquely determined, and we define $d^{\weak}_{L,k}\omega:=\eta.$
\end{definition}

Lott showed that the operator $d^{\weak}_{L,k}\colon \operatorname{Dom}(d^{\weak}_{L,k}) \subset \Omega^k_{L^2}(X) \rightarrow \Omega^{k+1}_{L^2}(X)$ is closed \cite[Lemma 2.16]{Lott_eigenvalues_18}. We set $d^{\weak}_{L,-1}=0$, and $d^{\weak}_{L,n}=0$. For each $k=0,\ldots,n$, the Hilbert-space adjoint of the differential is denoted $(d^{\weak}_{L,k-1})^*$. With these operators, one obtains the following Hilbert complex
$$
0
\rightarrow
\Omega^0_{L^2}(X)
\xrightarrow{d^{\weak}_{L,0}}
\Omega^1_{L^2}(X)
\xrightarrow{d^{\weak}_{L,1}}
\Omega^2_{L^2}(X)
\xrightarrow{d^{\weak}_{L,2}}
\cdots
\xrightarrow{d^{\weak}_{L,n-1}}
\Omega^n_{L^2}(X)
\rightarrow
0.
$$
\begin{definition}
The weak abstract Hodge form in degree $k$ is the quadratic form
$$
Q^{\mathrm{abs},\weak}_{L,k}(\omega)
:=
\|d^{\weak}_{L,k}\omega\|_{\Omega^{k+1}_{L^2}(X)}^2
+
\|(d^{\weak}_{L,k-1})^*\omega\|_{\Omega^{k-1}_{L^2}(X)}^2,
$$
with form domain
$\operatorname{Dom}(Q^{\mathrm{abs},\weak}_{L,k}) := \operatorname{Dom}(d^{\weak}_{L,k}) \cap \operatorname{Dom}\big((d^{\weak}_{L,k-1})^*\big)$. The associated non-negative self-adjoint operator, called \textit{Lott's weak abstract Hodge Laplacian}, is denoted by $\Delta^{\mathrm{abs},\weak}_{L,k}$.
\end{definition}

We define the\textit{ weak quotient Hilbert space in degree $k$} by
$$
\Omega^k_{L^2}(X)/
\overline{\operatorname{Im}(d^{\weak}_{L,k-1})}^{\,\Omega^k_{L^2}(X)}.
$$
For $\omega\in\Omega^k_{L^2}(X)$, we write its equivalence class as $[\omega]$.

\begin{definition}\label{Defintion: Lott weak quotient Laplacian}
The closed \textit{weak quotient form in degree $k$} is the quadratic form
$$
Q^{\mathrm q,\weak}_{L,k}([\omega])
:=
\|d^{\weak}_{L,k}\omega\|_{\Omega^{k+1}_{L^2}(X)}^2,
$$
with form domain
$ \operatorname{Dom}(Q^{\mathrm q,\weak}_{L,k}) := \operatorname{Dom}(d^{\weak}_{L,k})/\overline{\operatorname{Im}(d^{\weak}_{L,k-1})}$, taking the closure with respect to the norm on $\Omega^k_{L^2}(X)$. The associated non-negative self-adjoint operator,  called \textit{Lott's weak quotient Laplacian}, is denoted by $\Delta^{\mathrm{q,\weak}}_{L,k}$.
\end{definition}

With this setup, Lott proved the following results, which will assist us later on in the paper.

\begin{thm}[\protect{\cite[Corollary 5.17 and Proposition 5.18]{Lott_eigenvalues_18}}]
    Let $(X,d)$ be a compact $n$-dimensional Alexandrov space. Then, for all $k=0,...,n$,
    \begin{itemize}
        \item[(1)] $\mathrm{Im}(d_{L,k}^{\weak})$ is closed.
        \item[(2)] $(I+\Delta_{L,k}^{q,\weak})^{-1}$ is compact. 
    \end{itemize}
\end{thm}

It is a standard fact that once (2) holds in the theorem above, the spectrum associated to $\Delta_{L,k}^{q,\weak}$ is discrete \cite[Theorem 6.29]{Kato-pert-lin-ops-66}. Along with proving these results, Lott relates $\ker(\Delta_{L,k}^{q,\weak})$ to the Goresky–MacPherson intersection homology groups of the Alexandrov space, and gives eigenvalue bounds for this operator. 

We end this section with an illustrative example, comparing the strong/weak extensions to the minimal/maximal extensions on the interval $[0,1]$. The example shows that the method of extending these operators may look similar; however they correspond to different boundary conditions. This example is extended from \cite[Example 2.13]{Lott_eigenvalues_18}.

\begin{exmp}\label{Example: min/max weak/strong}
    Let $X=[0,1]$ and $X^*=(0,1)$. We see that $\Omega_{L^2}^0(X)=L^2\left(0,1\right)$, and we have $\Omega_{L^2}^{1}(X)\cong L^2\left(0,1\right)$. First we look at the classical maximal and minimal extensions, then the extensions via the Alexandrov framework.
    \begin{itemize}
        \item[--] Minimal: $\overline{C_c^{\infty}(0,1)}^{||\cdot||^2+||d\cdot||^2} = H_0^1(0,1)$, thus $\Dom(d^{\min}_0)= H_0^1(0,1)$.
        
        \item[--] Maximal: $\Dom(d^{\max}_0)=\{ f \in L^2(0,1) \ | \ f'\in L^2(0,1) \}$, i.e.\ $\Dom(d^{\max}_0) = H^1(0,1)$.

        \item[--] Strong: $\Dom(d^{\strong}_{L,0}) = \overline{\Lip([0,1])}^{||\cdot||^2+||d\cdot||^2} =H^1(0,1)$.

        \item[--] Weak: As seen in \cite[Example 2.13]{Lott_eigenvalues_18}, $\Dom(d^{\weak}_{L,0})=H_0^1(0,1)$.
        \end{itemize}
    We can see that, unlike the classical inclusion $\Dom(d^{\min})\subseteq\Dom(d^{\max})$, for the strong and weak extensions we do not have $\Dom(d^{\strong}) \subset \Dom(d^{\weak})$.
    
\end{exmp}

\section{Gigli meets Lott}
In this section, we will prove Theorem~\ref{Theorem: Equivillence of full abstract hodge laplacians}. The idea is to show that the $L^2$ spaces and the relevant differential/form domains are identified by unitary maps, and that the differentials defined by both Lott and Gigli commute via these isomorphisms. If this is true, then we can show that the energy functionals are equivalent, and then use the fact that the generators are unique, and hence the Laplacians must be equivalent. Before we begin, we make the following convention: as we only deal with the strong extension of Gigli, we will write, unless otherwise stated, $d_{G,k}:=d^{\strong}_{G,k}$ and $d^*_{G,k}:=(d^{\strong}_{G,k})^*.$

First, recall that in the construction and uniqueness proof for the cotangent module, one defines a set, denoted here by $V_G$, and considers its closure. The set $V_G$ is built via functions in the Sobolev class. On the other hand, Lott uses Lipschitz functions, so it is reasonable to want to use Lipschitz functions to build the cotangent module, thus providing a natural identification. We therefore first show that the Lipschitz version of the set $V_G$ is dense within $V_G$. The subsequent lemma does exactly this. Let us explicitly define what the sets in question are.

\begin{definition}
    Let $(X,d,m)$ be a compact metric measure space. We define the set $V_G$ to be 
    $$
V_{\mathrm{G}}
:=
\left\{
\sum_{i=1}^N \chi_{E_i}\,df_i
\;\middle|\;
(E_i)_{i=1}^N \text{ is a Borel partition of }X,\ f_i\in S^2(X)
\right\}
\subset L^2(T^*X).
    $$
    Furthermore, we define
    $$
V_{\mathrm{\Lip}}
:=
\left\{
\sum_{i=1}^N \chi_{E_i}\,du_i
\;\middle|\;
(E_i)_{i=1}^N \text{ is a Borel partition of }X,\ u_i\in \operatorname{Lip}(X)
\right\}.
    $$
\end{definition}

\begin{lemma}\label{Lemma: V_Lip dense in V_G}
Let $(X,d,m)$ be a compact metric measure space. Assume that
$\operatorname{Lip}(X)$ is dense in $W^{1,2}(X)$ with respect to the $W^{1,2}$-norm. Then $V_{\mathrm{Lip}}$ is dense in $V_{\mathrm{G}}$ with respect to the
$L^2(T^*X)$-norm.
\end{lemma}
\begin{proof}
First let us show that $W^{1,2}(X)$ is dense in $S^2(X)$ with respect to the seminorm 
$$f \mapsto ||Df||_{L^2}
$$ 
on $S^2(X)$. Indeed, fix $f\in S^2(X)$. For $M\in\mathbb{N}$, define
$$
T_M(t):=\max\{-M,\min\{t,M\}\},
\qquad
R_M(t):=t-T_M(t).
$$
Since $T_M$ is Lipschitz, the chain rule \cite[Theorem 2.1.28]{Gigli_lectures_20} gives $T_M\circ f\in S^2(X)$. Since $|T_M\circ f|\le M$, and $m(X)<\infty$, we have 
$$
T_M\circ f\in L^2(m)\cap S^2(X)=W^{1,2}(X).
$$ Now $f-T_M\circ f = R_M\circ f$, so by \cite[Theorem 2.1.28]{Gigli_lectures_20} again $|D(f-T_M\circ f)| = |R_M'|\circ f\,|Df|$, $m\text{-a.e.}$ As $R_M(t)$ is Lipschitz, thus differentiable a.e. on $\mathbb{R}$, extend to all of $\mathbb{R}$ by assigning $R'_M(\pm M)=1$. Since $R_M'(t)=0$ for $|t|<M$ and $|R_M'|\le 1$, it follows that
$$
|D(f-T_M\circ f)|\le \chi_{\{|f|\ge M\}}\,|Df|
\qquad m\text{-a.e.}
$$
Because $|Df|\in L^2(m)$, dominated convergence gives $\||D(f-T_M\circ f)|\|_{L^2(m)}\rightarrow 0$. Thus $T_M\circ f\in W^{1,2}(X)$ and $T_M\circ f\rightarrow f$ in the semi-norm $f\mapsto \||Df|\|_{L^2(m)}$, proving the claim.

Now, fix $f\in S^2(X)$ and $\varepsilon>0$. By the claim, choose $g\in W^{1,2}(X)$ such that 
$$
\||D(f-g)|\|_{L^2(m)}<\frac{\varepsilon}{2}.
$$
By the density assumption, choose $u\in \operatorname{Lip}(X)$ such that $\|u-g\|_{W^{1,2}(X)}<\frac{\varepsilon}{2}$. In particular,
$$
\|D(u-g)\|_{L^2(m)}\le \|u-g\|_{W^{1,2}(X)}<\frac{\varepsilon}{2}.
$$
By sub-additivity of the minimal weak upper gradient,
$$
|D(f-u)|\le |D(f-g)|+|D(g-u)|
\qquad m\text{-a.e.}
$$
Hence
$$
\|D(f-u)\|_{L^2(m)}
\le
\|D(f-g)\|_{L^2(m)}+\|D(g-u)\|_{L^2(m)}
<\varepsilon.
$$
Therefore $\operatorname{Lip}(X)$ is dense in $S^2(X)$ with respect to the semi-norm $f\mapsto \||Df|\|_{L^2(m)}$.

Finally, take $v=\sum_{i=1}^N \chi_{E_i}\,df_i\in V_G$, where $(E_i)_{i=1}^N$ is a Borel partition of $X$ and each $f_i\in S^2(X)$. Let $\varepsilon>0$. For each $i=1,\dots,N$, choose $u_i\in \operatorname{Lip}(X)$ such that
$$
\|D(f_i-u_i)\|_{L^2(m)}<\frac{\varepsilon}{\sqrt N}.
$$
Define $w:=\sum_{i=1}^N \chi_{E_i}\,du_i\in V_{\mathrm{Lip}}$.
Then
$$
v-w=\sum_{i=1}^N \chi_{E_i}\,d(f_i-u_i).
$$
By the norm formula for simple cotangent elements,
$$
\|v-w\|_{L^2(T^*X)}^2
=
\sum_{i=1}^N \int_{E_i}|D(f_i-u_i)|^2\,dm.
$$
Therefore
$$
\|v-w\|_{L^2(T^*X)}^2
\le
\sum_{i=1}^N \|D(f_i-u_i)\|_{L^2(m)}^2
<
\sum_{i=1}^N \frac{\varepsilon^2}{N}
=
\varepsilon^2.
$$
So $\|v-w\|_{L^2(T^*X)}<\varepsilon$. Thus
$V_{\mathrm{Lip}}$ is dense in $V_G$.
\end{proof}

\begin{lemma}\label{Lemma: V_Lip^k is dense in L^2(Lamda^k T^*X)}
Let $(X,d,m)$ be a compact $\mathrm{RCD}(K,n)$ space, and let $D \subset L^2(T^*X)$ be a dense linear subspace such that $|w| \in L^\infty(m)$, for every $w \in D$. For each $k \geq 1$, define
$$
\mathcal{V}_D^k
:=
\mathrm{span}\bigl\{
w_1 \wedge \cdots \wedge w_k
\;:\;
w_i \in D
\bigr\}.
$$
Then $\mathcal{V}_D^k$ is dense in $L^2(\Lambda^k T^*X)$.
\end{lemma}

\begin{proof}
Let $w_1,\dots,w_k \in D$. Since $|w_i| \in L^\infty(m)$ for every
$i$, we have
$$
|w_1 \wedge \cdots \wedge w_k|
\leq
|w_1| \cdots |w_k|
\in L^\infty(m).
$$
As $m(X) < \infty$, it follows that $w_1 \wedge \cdots \wedge w_k \in L^2(\Lambda^k T^*X)$, so $\mathcal{V}_D^k$ is well defined.

Now, set $H := L^2(T^*X)$. Thanks to \cite[Lemma 3.2.21]{Gigli_lectures_20} (applied iteratively), we know that the span of $w_1\otimes...\otimes w_k$, $w_i \in D$, is dense within $H^{\otimes k}$, where $\otimes$ is the tensor product of Hilbert modules. Furthermore, the $k$-exterior power is obtained from the $k$-fold tensor product by passing to the alternating quotient \cite[83]{Gigli_lectures_20}. This map is continuous, and maps the above dense span onto $\mathcal{V}_D^k$. Then $\mathcal{V}_D^k$ is dense within $L^2(\Lambda^kT^*X)$. 
\end{proof}

\begin{definition} Let $(X,d,m)$ be a compact RCD$(K,n)$ space. For each $k\geq 1$, we define the following set to be the \textit{span of the simple $k$-wedges},
$$
V_{\mathrm{Lip}}^k
:=
\operatorname{span}\bigl\{
\omega_1 \wedge \cdots \wedge \omega_k
\;:\;
\omega_i \in V_{\mathrm{Lip}}
\bigr\}.
$$
\end{definition}
Note that $V_{\Lip}^1=V_{\Lip}$.

\begin{corollary}\label{Cor: Corollary of lemma on density of forms}
Let $(X,d,m)$ be a compact RCD$(K,n)$ space. If $\mathrm{Lip}(X)$ is dense in $W^{1,2}(X)$, with respect to the $W^{1,2}$ norm, then $\mathcal{V}_{\mathrm{Lip}}^k$ is dense in $L^2(\Lambda^k T^*X)$.
\end{corollary}

\begin{proof}
By Lemma~\ref{Lemma: V_Lip dense in V_G} and the fact that $V_G$ is dense, the subspace $V_{\mathrm{Lip}}$ is dense in $L^2(T^*X)$. Moreover, every $\omega \in V_{\mathrm{Lip}}$ has essentially bounded pointwise norm. Indeed, if $ \omega=\sum_{i=1}^N \chi_{E_i}du_i$ with $u_i\in \mathrm{Lip}(X)$, then
$$
|\omega|
=
\sum_{i=1}^N \chi_{E_i}\,|du_i|
\leq
\max_{1\leq i\leq N} \operatorname{Lip}(u_i)
\qquad  m\text{-a.e.}
$$
Hence $|\omega| \in L^\infty( m)$ for every $\omega \in V_{\mathrm{Lip}}$.

Therefore the preceding Lemma~\ref{Lemma: V_Lip^k is dense in L^2(Lamda^k T^*X)} applies with $D=V_{\mathrm{Lip}}$, and yields that
$$
V_{\mathrm{Lip}}^k
=
\operatorname{span}\bigl\{
\omega_1 \wedge \cdots \wedge \omega_k
\;:\;
\omega_i \in V_{\mathrm{Lip}}
\bigr\}
$$
is dense in $L^2(\Lambda^k T^*X)$.
\end{proof}
 
\begin{prop}\label{Prop: isomorphism between G-L 1-forms}
    Let $(X,d,m)$ be a compact $n$-dimensional Alexandrov space, with $m=\mathcal{H}^n$. Then there exists an $L^\infty$-linear unitary isomorphism $I_1\colon L^2(T^*X) \rightarrow \Omega_{L^2}^1(X)$, such that for all $f\in$ $\Lip(X)$, $I_1(df) = \rho(df)$ in $L^2$ on $X^*$.
\end{prop}
\begin{proof} First, let us show that if $f\in \Lip(X)$, then $|df|_G = |\rho(df)|_L$, $\mc \text{ on } X^*$.
Here $|df|_G$ is Gigli's pointwise norm and $|\rho(df)|_L$ is the pointwise norm used in Lott \cite{Lott_eigenvalues_18}. That is, if $f\in S^2(X)$, then $|df| = |Df|$, $\mc$ \cite[Theorem 4.1.1 (i)]{Gigli_lectures_20}.
Thanks to \cite[Section 2.2]{Gigli--Kuwada--Ohta_13}, $|Df| = |\nabla_L f| \text{a.e. on $X^*$}$. By definition $\rho(df)$ is the chart-wise differential of $f|_{X^*}$ \cite[Section 2.1]{Lott_eigenvalues_18}. The gradient length is exactly the local Lipschitz constant $|\nabla_L f|$ $m$-a.e. \cite[Section 2.2]{Gigli--Kuwada--Ohta_13}. Therefore,
$$
|\rho(df)|_L = |\nabla_L f| = |Df| = |df|_G,
$$
proving the claim. 

Recall, $V_{\Lip} \subseteq V_G$. We know Lipschitz functions are dense within $W^{1,2}(X)$ functions for Alexandrov spaces \cite[Proposition 6.1.8]{Gigli_lectures_20}, thus we can apply Lemma~\ref{Lemma: V_Lip dense in V_G}. Since $V_G$ is dense within $L^2(T^*X)$, $V_{\Lip}$ is also. 
 
Now, define $I'_1 \colon V_{\Lip} \rightarrow \Omega^1_{L^2}(X)$ by $I'_1(\sum_i^N \chi_{A_i}df_i) := \sum_i^N\chi_{A_i}\rho(df_i),$ for $\omega\in V_{\Lip}$.  This map is well defined, since if $\sum_{i=1}^N \chi_{A_i} df_i = \sum_{j=1}^M \chi_{B_j} dg_j$, then on $A_i\cap B_j$, $df_i=dg_j$ $m$-a.e. thus $|d(f_i-g_j)|_G =0.$ By the claim above, we see that this gives that $\rho(df_i)=\rho(dg_j)$, therefore 
\begin{align*}
    \sum_{i=1}^N\chi_{A_i}\rho(df_i) &=\sum_{i,j}\chi_{A_i\cap B_j}\rho(df_i), \\
    &= \sum_{i=1}^M\chi_{B_i}\rho(dg_i).
\end{align*}
 Furthermore, again by the claim, we see that $I'_1$ is an isometry. Combining this with the fact that $V_{\Lip}$ is dense in $L^2(T^*X)$, and the codomain $\Omega^1_{L^2}(X)$ is complete, we may extend $I'_1$ uniquely to an isometric linear map 
$$
I_1\colon L^2(T^*X) \rightarrow \Omega_{L^2}^1(X).
$$
This map is $L^\infty$-linear:  we have the identity $I_1(h\omega)=hI_1(\omega)$, for $\omega\in V_{\Lip}$, and $h$ a characteristic function. We extend to $h$ being a simple function by linearity. Now, we can fix $h$ and show the identity for $\omega\in L^2(T^*X)$, using density of $V_{\Lip}$ in $L^2(T^*X)$. Similarly, now fixing $\omega \in L^2(T^*X)$, we can extend to $L^\infty$ functions, via simple functions being dense in $L^\infty$ functions. Thus, for $\omega \in L^2(T^*X)$, and $h \in L^\infty$, $I_1(h\omega)=hI_1(\omega)$. 

We now show that $I_1$ is surjective. Let $\eta = \rho(\omega)$, where $\omega = \sum_{i=1}^N f_idg_i \in \Omega_{\Lip}^1(X)$, and note that since $X$ is compact, $f_i\in L^\infty$ and $dg_i\in L^2(T^*X)$ thus $\alpha:=\sum_{i=1}^Nf_idg_i\in L^2(T^*X)$. Using $L^\infty$-linearity of $I_1$,
\begin{align*}
I_1(\alpha) &= \sum_{i=1}^Nf_i\rho(dg_i),\\
&=\eta,
\end{align*}
thus $\rho(\Omega_{\Lip}^1(X))\subseteq\Ran(I_1)$. Thanks to \cite[Lemma 2.11]{Lott_eigenvalues_18}, we know that $\rho(\Omega_{\Lip}^1(X))$ is dense in $\Omega_{L^2}^1(X)$, and as $I_1$ is an isometry, then $\Ran(I_1)=\Omega_{L^2}^1(X)$, and $I_1$ is surjective. Finally, as $I_1$ is $L^\infty$-linear, isometric and surjective, it is a unitary module isomorphism.
\end{proof}

\begin{prop}\label{Proposition: Unitary iso for k-forms}
    Let $(X,d,m)$ be a compact $n$-dimensional Alexandrov space, where $m = \mathcal{H}^n$. For $1 \leq k \leq n$, there exists an $L^\infty$-linear unitary module isomorphism 
    $$
I_k\colon L^2(\Lambda^k T^*X) \rightarrow\Omega_{L^2}^k(X),
    $$
    such that for all $f_0,...,f_k\in \Lip(X)$,
    $$
I_{k}(f_0df_1\wedge...\wedge df_{k})=f_0I_1(df_1)\wedge ... \wedge I_1(df_{k}),
    $$
    in $L^2$.
\end{prop}
\begin{proof} The case $k=1$ was dealt with in Proposition~\ref{Prop: isomorphism between G-L 1-forms}. Let $2\leq k\leq n$ and recall $V_{\Lip}^k \subset L^2(\Lambda^kT^*X)$. By Proposition~\ref{Prop: isomorphism between G-L 1-forms}, $I_1$ preserves pointwise norms, and for $w_1,...,w_k\in V_{\Lip}$ 
$$
|I_1(w_1)\wedge\cdots\wedge I_1(w_k)|\leq \prod_{i=1}^k|w_i|\in L^\infty(m),
$$
so $I_1(w_1)\wedge\cdots\wedge I_1(w_k)\in\Omega^k_{L^2}(X)$. We now define $J_k\colon V_{\mathrm{\Lip}}^k\rightarrow\Omega^k_{L^2}(X)$ via
$$
J_k\left(\sum_{a=1}^N w_{a,1}\wedge\cdots\wedge w_{a,k}\right)
:=
\sum_{a=1}^N I_1(w_{a,1})\wedge\cdots\wedge I_1(w_{a,k}),
$$
where $w_{a,i}\in V_{\mathrm{\Lip}}$. We first show that $J_k$ is well defined. By Proposition~\ref{Prop: isomorphism between G-L 1-forms}, $I_1$ preserves pointwise inner products. Therefore, for $w_1,\ldots,w_k,v_1,\ldots,v_k\in V_{\mathrm{\Lip}}$, the determinant formula for the pointwise inner product on exterior powers gives
\begin{align*}
\langle I_1(w_1)\wedge\cdots\wedge I_1(w_k),I_1(v_1)\wedge\cdots\wedge I_1(v_k)\rangle
&=\det(\langle w_i,v_j\rangle)_{i,j}\\
&=\langle w_1\wedge\cdots\wedge w_k,v_1\wedge\cdots\wedge v_k\rangle,
\end{align*}
$m$-a.e. Hence, by bilinearity and integration, for any finite sums $w=\sum_{a=1}^N w_{a,1}\wedge\cdots\wedge w_{a,k}$ and $v=\sum_{b=1}^M v_{b,1}\wedge\cdots\wedge v_{b,k}$, the corresponding sums on the right-hand side of the definition of $J_k$ have $L^2$ inner product equal to $\langle w,v\rangle_{L^2}$. In particular, if $w=0$, then the corresponding sum has $L^2$ norm zero. Thus every representation of zero is mapped to zero, and hence two representations of the same element have the same image. Therefore $J_k$ is well defined. 

Taking $v=w$ in the previous identity gives $\|J_k(w)\|_{L^2}=\|w\|_{L^2(\Lambda^kT^*X)}$ for every $w\in V_{\mathrm{\Lip}}^k$. Thus $J_k$ is an isometry. Since $V_{\mathrm{\Lip}}^k$ is dense in $L^2(\Lambda^kT^*X)$ by Corollary~\ref{Cor: Corollary of lemma on density of forms}, $J_k$ extends uniquely to a linear isometry
$$
I_k\colon L^2(\Lambda^kT^*X)\rightarrow\Omega^k_{L^2}(X).
$$
Arguing as we did in Proposition~\ref{Prop: isomorphism between G-L 1-forms}, first for characteristic functions and then via approximations, it follows that $I_{k}$ is $L^\infty$-linear.

By construction, and since $I_k$ is $L^\infty$-linear, we have that for $f_0,...,f_k\in \Lip(X)$,
$$
I_k(f_0df_1\wedge...\wedge d f_k) = f_0I_1(df_1)\wedge ...\wedge I_1(df_k).
$$
Finally, we want to show that $I_k$ is surjective. Take any element in $\rho(\Omega_{\Lip}^{k}(X))$. By definition of $\Omega_{\Lip}^{k}(X)$ we can write this as $\eta=\rho(w)$, where $w=\sum_{i=1}^N f_{0,i} df_{1,i} ...df_{k,i}$, with $f_{l,i}\in\Lip(X)$. Let $\alpha := \sum_{i=1}^N f_{0,i} df_{1,i} \wedge ...\wedge df_{k,i}$.
Applying $I_{k}$, we see that 
\begin{align*}
I_{k}(\alpha) &= \sum_{i=1}^N f_{0,i} \rho(df_{1,i}) \wedge ...\wedge \rho(df_{k,i}), \\
&= \eta.
\end{align*}
This shows that $\rho(\Omega_{\Lip}^{k}(X))\subseteq \Ran(I_{k})$. By  \cite[Lemma 2.11]{Lott_eigenvalues_18}, we know that $\rho(\Omega_{\Lip}^{k}(X))$ is dense in $\Omega_{L^2}^{k}(X)$. The range of $I_k$ is closed, because $I_k$ is an isometry. As it contains the dense set $\rho(\Omega_{\Lip}^k(X))$, $ \Ran(I_{k}) =\Omega_{L^2}^{k}(X)$. 
\end{proof}

\begin{remark}
    On an $n$-dimensional compact Alexandrov space, we set $I_{k}=0$ for $k<0$ and $k >n$. We use that $I_0f=f|_{X^*}$.
\end{remark}

Now that the ambient $L^2$ spaces have been identified, we must check if the differentials defined by Gigli and Lott respect these isomorphisms defined above. Before we prove this, we will prove the following lemma, which will assist us in the proof of Proposition~\ref{Prop: G-L differentials k forms}.
 
\begin{lemma}\label{Lemma: Prop 3 lemma}
Let $(X,d,m)$ be a compact $\mathrm{RCD}(K,n)$ space. Let $0\leq k\leq n$, let
$f_0,...,f_k\in \Lip(X)$, and define the $k$-form $\eta := f_0\,df_1\wedge\cdots\wedge df_k\in L^2(\Lambda^kT^*X)$. Then:
\begin{enumerate}
    \item $\eta\in \Dom(d_{G,k})$;
    \item $d_{G,k}\eta = df_0\wedge df_1\wedge\cdots\wedge df_k
    \in L^2(\Lambda^{k+1}T^*X)$;
    \item there exists a sequence $\eta_j\in \TestForm^k(X)$ such that
    $$
    \eta_j\rightarrow \eta \quad \text{in } L^2(\Lambda^kT^*X),
    \qquad
    d_{G,k}\eta_j\rightarrow df_0\wedge\cdots\wedge df_k
    \quad \text{in } L^2(\Lambda^{k+1}T^*X).
    $$
\end{enumerate}
In particular, $\eta$ lies in the graph closure of $\TestForm^k(X)$.
\end{lemma}

\begin{proof}
 Recall the following fact: for every $f\in \Lip(X)$, we can find $f_j \in \mathrm{Test}^\infty(X)$ such that $f_j \rightarrow f$ in $W^{1,2}$ and $\sup_j(||f_j||_{L^{\infty}}+||d f_j||_{L^{\infty}})<\infty$ \cite[(3.2.3)]{Gigli-NSDGATP-18}. Now, let $f_0,...,f_k\in \Lip(X)$. Again, recall $ |Df_i|\leq \mathrm{\Lip}(f_i)$ $m$-a.e. Thus $df_i\in L^\infty(T^*X)$ for every $i=0,...,k$. Hence
$$
|\eta|
\leq |f_0|\,|df_1|\cdots |df_k|\in L^\infty(X),
$$
and therefore $\eta\in L^2(\Lambda^kT^*X)$.

Thus, for each $f_i$, $i=0,...,k$ we can choose $f_{i,j}\in \mathrm{Test}^\infty(X)$.
Define 
$$
\eta_j:= f_{0,j}\,df_{1,j}\wedge\cdots\wedge df_{k,j} \in \TestForm^k(X).
$$
It follows from \cite[Proposition 6.4.3]{Gigli_lectures_20} that $d_{G,k}(\eta_j) = df_{0,j}\wedge df_{1,j}\wedge\cdots\wedge df_{k,j}$.

We first prove that $\eta_j\rightarrow\eta$ in $L^2(\Lambda^kT^*X)$. We use the telescoping decomposition
$$
\begin{aligned}
\eta_j-\eta
={}&
(f_{0,j}-f_0)\,df_{1,j}\wedge\cdots\wedge df_{k,j} \\
&+
\sum_{r=1}^k
f_0\,
df_1\wedge\cdots\wedge df_{r-1}
\wedge (df_{r,j}-df_r)
\wedge df_{r+1,j}\wedge\cdots\wedge df_{k,j}.
\end{aligned}
$$
The inequality
$$
|\alpha_1\wedge\cdots\wedge \alpha_\ell|
\leq \prod_{j=1}^{\ell}|\alpha_j|,
$$
together with the uniform $L^\infty$ bounds, gives that each summand is bounded in $L^2$ by a constant times either $\|f_{0,j}-f_0\|_{L^2}$ or $\|df_{r,j}-df_r\|_{L^2}$. Since $f_{i,j}\rightarrow f_i$ strongly in $W^{1,2}(X)$, both these terms converge to zero. Therefore $\eta_j\rightarrow\eta$ in $L^2(\Lambda^kT^*X)$. Similarly,
$$
df_{0,j}\wedge\cdots\wedge df_{k,j}
\rightarrow 
df_0\wedge\cdots\wedge df_k
\quad\text{in }L^2(\Lambda^{k+1}T^*X).
$$
Indeed, using another telescoping decomposition,
\begin{align*}
df_{0,j}\wedge &df_{1,j}\wedge\cdots\wedge df_{k,j} - df_0\wedge df_1\wedge\cdots\wedge df_k \\
&=
\sum_{r=0}^k
df_0\wedge\cdots\wedge df_{r-1}
\wedge (df_{r,j}-df_r)
\wedge df_{r+1,j}\wedge\cdots\wedge df_{k,j},
\end{align*}
with the convention that empty wedge products are $1$ for when $r=0,k$. Again, using
$$
|\alpha_1\wedge\cdots\wedge \alpha_\ell|
\leq \prod_{j=1}^{\ell}|\alpha_j|,
$$
taking $L^2$ norms, convergence follows from the strong
$W^{1,2}$ convergence of $f_{i,j}$ to $f_i$. Therefore, we have produced a sequence $\eta_j\in \TestForm^k(X)$ such that $\eta_j\rightarrow\eta$ in $L^2(\Lambda^kT^*X)$, and
$d_{G,k}\eta_j \rightarrow df_0\wedge\cdots\wedge df_k$ in $L^2(\Lambda^{k+1}T^*X)$. Since $d_{G,k}$ is closed, it follows that
$\eta\in \Dom(d_{G,k})$, and $d_{G,k}\eta=df_0\wedge\cdots\wedge df_k$. This proves the lemma.
\end{proof}

\begin{prop}\label{Prop: G-L differentials k forms}
Let $(X,d)$ be a compact, $n$-dimensional Alexandrov space, and let $0 \leq k \leq n-1$. Then
$$
I_k\big(H_d^{1,2}(\Lambda^kT^*X)\big)
=
\Dom(d_{L,k}^{\strong}),
$$
and for all $w\in H_d^{1,2}(\Lambda^kT^*X)$, $d_{L,k}^{\strong}(I_k(w))=I_{k+1}(d_{G,k} w)$.
\end{prop}

\begin{proof}
Let $0\leq k\leq n-1$, and let
$w=f_0df_1\wedge\cdots\wedge df_k$, with
$f_0,\ldots,f_k\in\operatorname{Test}^{\infty}(X)\subset \Lip(X)$, where for $k=0$ we interpret
$w=f_0$. By Proposition~\ref{Proposition: Unitary iso for k-forms}, together with the canonical identification $I_0$ in degree zero,
we have 
$$
I_k(f_0\,df_1\wedge\cdots\wedge df_k) = \rho(f_0df_1\cdots df_k),$$ 
and 
$$
I_{k+1}(df_0\wedge df_1\wedge\cdots\wedge df_k) = \rho(df_0)\wedge\rho(df_1)\wedge\cdots\wedge\rho(df_k).
$$ For this generator $w$ of $\mathrm{TestForm}^k(X)$, the defining formula for the exterior differential gives
\begin{align}\label{Equation: intertwining formula on TestForm k}
d_{L,k}^{\strong}(I_k(w))
&=
\rho(df_0)\wedge\rho(df_1)\wedge\cdots\wedge\rho(df_k) \notag\\
&=
I_{k+1}(df_0\wedge df_1\wedge\cdots\wedge df_k) \notag\\
&=
I_{k+1}(d_{G,k} w).
\end{align}
Every element of $\TestForm^k(X)$ is a finite linear combination of such generators, and all maps involved are linear. Thus
\eqref{Equation: intertwining formula on TestForm k} holds for every
$w\in \TestForm^k(X)$.
Let us show that
\begin{equation}\label{Claim 1}
I_k\big(H_d^{1,2}(\Lambda^kT^*X)\big)
\subseteq
\Dom(d_{L,k}^{\strong}).
\end{equation}
Indeed, let $w\in H_d^{1,2}(\Lambda^kT^*X)$. By definition of
$H_d^{1,2}(\Lambda^kT^*X)$ as the graph closure of $\TestForm^k(X)$, there exist $w_j\in \TestForm^k(X)$
such that $w_j\rightarrow w$ in $L^2(\Lambda^kT^*X)$,
and
$d_{G,k} w_j\rightarrow d_{G,k} w$ in $L^2(\Lambda^{k+1}T^*X)$. Applying $I_k$ and $I_{k+1}$ gives $I_k w_j\rightarrow I_k w$ in $\Omega^k_{L^2}(X)$, and $I_{k+1}(d_{G,k} w_j)\rightarrow I_{k+1}(d_{G,k} w)$ in $\Omega^{k+1}_{L^2}(X)$.

Since $w_j\in \TestForm^k(X)$, each $I_k w_j$ lies in
$\rho(\Omega^k_{\Lip}(X))$. Thus there exist
$\alpha_j\in \Omega^k_{\Lip}(X)$ such that $\rho(\alpha_j)=I_k w_j$. By \eqref{Equation: intertwining formula on TestForm k},
$\rho(d\alpha_j) = d_{L,k}^{\strong}(I_k w_j) = I_{k+1}(d_{G,k} w_j)$.
Therefore $\rho(\alpha_j)\rightarrow I_k w$ in $\Omega^k_{L^2}(X)$, and $\rho(d\alpha_j)\rightarrow I_{k+1}(d_{G,k} w)$ in $\Omega^{k+1}_{L^2}(X)$. By the definition of the strong closed extension, this implies $I_k w\in \Dom(d_{L,k}^{\strong})$, and
\begin{equation}\label{Equation: identity for exterior derivative intertwining k}
d_{L,k}^{\strong}(I_k w)=I_{k+1}(d_{G,k} w).
\end{equation}
This is what we aimed to show. Now, we claim that
\begin{equation}\label{Claim 2}
\Dom(d_{L,k}^{\strong})
\subseteq
I_k\big(H_d^{1,2}(\Lambda^kT^*X)\big).
\end{equation}
By Lemma~\ref{Lemma: Prop 3 lemma}, for every
$f_0,...,f_k\in \Lip(X)$, the form
$\eta=f_0\,df_1\wedge\cdots\wedge df_k \in \Dom(d_{G,k})=H_d^{1,2}(\Lambda^kT^*X)$, and $I_k(\eta)=\rho(f_0df_1\cdots df_k)$.
Hence every Lipschitz generator of $\rho(\Omega^k_{\Lip}(X))$ lies in $I_k(H_d^{1,2}(\Lambda^kT^*X))$. Since $\rho(\Omega^k_{\Lip}(X))$ is the linear span of such generators, we obtain
$\rho(\Omega^k_{\Lip}(X)) \subseteq I_k\big(H_d^{1,2}(\Lambda^kT^*X)\big)$.

Now let $w\in H_d^{1,2}(\Lambda^kT^*X)$. From
\eqref{Equation: identity for exterior derivative intertwining k}, we have $d_{L,k}^{\strong}(I_k w)=I_{k+1}(d_{G,k} w)$.
Since $I_k$ and $I_{k+1}$ are unitary,
\begin{align*}
\|I_k w\|^2_{d_{L,k}^{\strong}}
&=
\|I_k w\|^2_{\Omega^k_{L^2}(X)}
+
\|d_{L,k}^{\strong}(I_k w)\|^2_{\Omega^{k+1}_{L^2}(X)} \\
&=
\|w\|^2_{L^2(\Lambda^kT^*X)}
+
\|d_{G,k} w\|^2_{L^2(\Lambda^{k+1}T^*X)} \\
&=
\|w\|^2_{H_d^{1,2}(\Lambda^kT^*X)}.
\end{align*}
Thus $I_k$ is an isometry from $H_d^{1,2}(\Lambda^kT^*X)$ onto its image, where the image is equipped with the graph norm of $d_{L,k}^{\strong}$. Since
$H_d^{1,2}(\Lambda^kT^*X)$ is complete, this image is complete, and therefore closed in the graph norm of $d_{L,k}^{\strong}$.

By definition, $\Dom(d_{L,k}^{\strong})$ is the graph closure of
$\rho(\Omega^k_{\Lip}(X))$ in $\Omega^k_{L^2}(X)$. Since $\rho(\Omega^k_{\Lip}(X)) \subseteq I_k\big(H_d^{1,2}(\Lambda^kT^*X)\big)$,
and the right-hand side is graph-closed, it follows that $\Dom(d_{L,k}^{\strong}) \subseteq I_k\big(H_d^{1,2}(\Lambda^kT^*X)\big)$, proving the claim.

Combining \eqref{Claim 1} and \eqref{Claim 2}, we obtain $I_k\big(H_d^{1,2}(\Lambda^kT^*X)\big)=\Dom(d_{L,k}^{\strong})$.
Moreover, \eqref{Equation: identity for exterior derivative intertwining k} gives $d_{L,k}^{\strong} (I_k w)=I_{k+1}(d_{G,k} w)$ for all $w\in H_d^{1,2}(\Lambda^kT^*X)$. 
\end{proof}

\begin{proof}[Proof of Theorem~\ref{Theorem: Equivillence of full abstract hodge laplacians}]
Propositions~\ref{Proposition: Unitary iso for k-forms} and \ref{Prop: G-L differentials k forms} give that $I_k$ is unitary, $I_k(\Dom(d_{G,k})) =\Dom(d_{L,k}^{\strong})$, and $I_{k+1}\circ d_{G,k}=d_{L,k}^{\strong}\circ I_k$, for all $k=0,...,n-1$ (note that the case $k=n$ is straightforward, since both differentials are zero by convention and using Proposition~\ref{Proposition: Unitary iso for k-forms}). Consequently one has the following relationship with the Hilbert-space adjoint: $I_k(\Dom((d_{G,k-1})^*))=\Dom((d_{L,k-1}^{\strong})^*)$, and $I_{k-1}\circ (d_{G,k-1})^*=(d_{L,k-1}^{\strong})^*\circ I_{k}$, for all $k=0,...,n.$ Therefore, 
$$
I_k(\Dom(d_{G,k}) \cap \Dom((d_{G,k-1})^*))=\Dom(d_{L,k}^{\strong}) \cap \Dom((d_{L,k-1}^{\strong})^*),
$$
and their associated quadratic forms are identified via $I_k$, and via uniqueness of self-adjoint operators associated to closed, non-negative quadratic forms, then we obtain that  $I_k\Delta_{G,k}^{abs,\strong} = \Delta_{L,k}^{abs,\strong} I_{k}$.
\end{proof}

In the remainder of this section, we will prove Theorem~\ref{Theorem: Equivillence of quotient Laplacians}. To do this, we must check that after taking the quotient with respect to the closure of the image, the isomorphisms descend to a well-defined map and that the energies match. Before proving the theorem, we first prove the following lemma.

\begin{lemma}\label{Lemma: images agree k}
Let $(X,d)$ be a compact $n$-dimensional Alexandrov space, and $1\leq k\leq n$. Then
$$
I_k(\mathrm{Im}(d_{G,k-1})) = \mathrm{Im}(d_{L,k-1}^{\strong}).
$$
In particular, their closures are equal.
\end{lemma}

\begin{proof}
The proof follows directly from Proposition \ref{Prop: G-L differentials k forms}:
\begin{align*}
I_k(\operatorname{Im}(d_{G,k-1})) &= d^{\mathrm{st}}_{L,k-1}\left(I_{k-1}\left(H_d^{1,2}(\Lambda^{k-1}T^*X)\right)\right)\\
&= d^{\mathrm{st}}_{L,k-1}\left(\operatorname{Dom}(d^{\mathrm{st}}_{L,k-1})\right)\\
&= \operatorname{Im}(d^{\mathrm{st}}_{L,k-1}).
\end{align*}
Since $I_k$ is unitary, it maps the closure of $\operatorname{Im}(d_{G,k-1})$ onto the closure of $\operatorname{Im}(d^{\mathrm{st}}_{L,k-1})$.
\end{proof}
 
\begin{thm}\label{Theorem: Equivillence of quotient Laplacians}
    Let $(X,d)$ be a compact $n$-dimensional Alexandrov space. Then, for all $k\in\{0,1,...,n\}$, there exists a unitary isomorphism 
    $$
    U_k\colon L^2(\Lambda^kT^*X)/ \overline{\mathrm{Im}(d_{G,k-1})} \rightarrow \Omega^k_{L^2}(X)/ \overline{\mathrm{Im}(d_{L,k-1}^{\strong})},
    $$
    such that
    $$
U_{k} \ \Delta_{G,k}^{q,\strong} = \Delta_{L,k}^{q,\strong} U_k \ .
    $$
\end{thm}
\begin{proof}
We split the proof into cases, first $k=n$, then for $0\leq k \leq n-1$.

$k=n$: Recall $d_{G,n}=0$ and $d^{\strong}_{L,n}=0$. Therefore the quotient quadratic forms are identically zero: $Q^{q,\strong}_{G,n}([w])=0$ and $Q^{q,\strong}_{L,n}([\eta])=0$. By Lemma~\ref{Lemma: images agree k}, $I_n \left(\overline{\Ima(d_{G,n-1})}\right) = \overline{\Ima(d^{\strong}_{L,n-1})}$. Therefore $I_n$ descends to a unitary isomorphism
$$
U_n\colon
L^2(\Lambda^nT^*X)\big/\overline{\Ima(d_{G,n-1})}
\rightarrow
\Omega^n_{L^2}(X)\big/\overline{\Ima(d^{\strong}_{L,n-1})}.
$$
Since both associated quadratic forms are zero, both associated self-adjoint operators are the zero operator. Therefore $U_n \Delta^{q,\strong}_{G,n} U_n^{-1} = \Delta^{q,\strong}_{L,n}$. This proves the theorem for $k=n$.

$0 \leq k \leq n-1$: We know from Lemma~\ref{Lemma: images agree k}, that
$ I_k \big(\overline{\mathrm{Im}(d_{G,k-1})}\big) = \overline{\mathrm{Im}(d_{L,k-1}^{\strong})}$, and by Proposition~\ref{Proposition: Unitary iso for k-forms}, we have that $I_k\colon L^2(\Lambda^kT^*X)\rightarrow \Omega_{L^2}^k(X)$
is a unitary isomorphism. Thus it follows that
$$
U_k\colon
L^2(\Lambda^kT^*X)/\overline{\mathrm{Im}(d_{G,k-1})}
\rightarrow
\Omega_{L^2}^k(X)/\overline{\mathrm{Im}(d_{L,k-1}^{\strong})},
$$
with $U_k([w])=[I_k(w)]$, is a well-defined unitary isomorphism.

Recall $Q^{q,\strong}_{G,k}$, the quadratic form on $H_d^{1,2}(\Lambda^kT^*X)/\overline{\mathrm{Im}(d_{G,k-1})}$, is given by $Q^{q,\strong}_{G,k}([w]) = ||d_{G,k}w||^2_{L^2}$. Similarly, the quadratic form $Q^{q,\strong}_{L,k}$ defined on $\Dom(d_{L,k}^{\strong}) /\overline{\mathrm{Im}(d_{L,k-1}^{\strong})}$, is given by
$Q^{q,\strong}_{L,k}([\eta]) = \|d_{L,k}^{\strong} \eta\|^2_{\Omega_{L^2}^{k+1}(X)}$. Note that both $Q^{q,\strong}_{G,k}$ and $Q^{q,\strong}_{L,k}$, are well defined: as $d_{G,k}d_{G,k-1}=0$ and $d^{\strong}_{L,k}d^{\strong}_{L,k-1}=0$, one has $\overline{\mathrm{Im}(d_{G,k-1})}\subset \ker(d_{G,k})$, and $\overline{\mathrm{Im}(d^{\strong}_{L,k-1})}\subset \ker(d^{\strong}_{L,k})$. Thus, for any $[w]\in H_d^{1,2}(\Lambda^kT^*X)/\overline{\mathrm{Im}(d_{G,k-1})}$,
we can choose a representative $w\in H_d^{1,2}(\Lambda^kT^*X)$. Using Proposition \ref{Prop: G-L differentials k forms}, we get $d_{L,k}^{\strong}(I_k w)=I_{k+1}(d_{G,k}w)$. Since $I_{k+1}$ is unitary, it follows that
\begin{align*}
Q^{q,\strong}_{L,k}(U_k([w]))
&=
Q^{q,\strong}_{L,k}([I_k w]) \\
&=
\|d_{L,k}^{\strong}(I_k w)\|^2_{\Omega_{L^2}^{k+1}(X)} \\
&=
\|I_{k+1}(d_{G,k}w)\|^2_{\Omega_{L^2}^{k+1}(X)} \\
&=
Q^{q,\strong}_{G,k}([w]).
\end{align*}
Therefore the closed quadratic forms $Q^{q,\strong}_{G,k}$ and $Q^{q,\strong}_{L,k}$ are identified by $U_k$. Hence, by uniqueness of the self-adjoint operator associated to a closed quadratic form, the associated operators $\Delta_{G,k}^{q,\strong}$ and $\Delta_{L,k}^{q,\strong}$ satisfy
$U_k\Delta_{G,k}^{q,\strong}U_k^{-1} = \Delta_{L,k}^{q,\strong}$.
\end{proof}

\section{Hodge Star and Hodge Theorem}
The phenomenon of two different closed extensions of the exterior derivative has been observed previously in the context of $L^2$ Hodge theory on singular and incomplete Riemannian spaces. In Cheeger’s seminal works \cite{Cheeger-80, Cheeger_79, Cheeger_83} on spaces with conical singularities, the minimal and maximal extensions of the de Rham differential arise naturally from different choices of ideal boundary conditions at the singular set. This perspective has since been developed in a variety of settings. In particular, Hunsicker--Mazzeo study the minimal and maximal $L^2$ de Rham complexes on manifolds with edge singularities and relate the resulting cohomologies to intersection cohomology \cite{Hunsicker-Eugenie-05}; see also  \cite{Albin-Leichtnam-Mazzeo-Piazza-18}.

The setting considered in the present paper is different. The above works are carried out on the smooth regular stratum of a suitably stratified space, equipped with a smooth Riemannian metric having prescribed conic, edge, or iterated-edge behaviour near the singular strata. For a general Alexandrov space, by contrast, $X^*$ is only a Riemannian Lipschitz manifold and no such smooth asymptotic model near the singular set is assumed. Moreover, the strong and weak extensions considered here are defined using Lott's globally defined Lipschitz forms and test forms, and should not in general be identified with the classical minimal and maximal extensions on the incomplete manifold $X^*$. Indeed, Example~\ref{Example: min/max weak/strong} already shows that their relationship can be different from the classical inclusion $d^{\min} \subset d^{\max}$.

We make the connection between the strong and weak extensions in this setting explicit via Theorem~\ref{Theorem: Hodge Star}. Throughout this section we write all statements in the oriented setting; by the convention of Section~\ref{Subsection: Prelim-Lott}, the non-orientable boundaryless case is obtained by working $\mathbb{Z}_2$-equivariantly on $\widehat{X}^*$.

\begin{proof}[Proof of Theorem~\ref{Theorem: Hodge Star}] Recall, for an Alexandrov space there exists a full-measure set $X^* \subset X$ that is a Lipschitz manifold \cite{Otsu_Shioya_Riemm_structure_AlexSpaces_94, DC-Strucuture}. By Teleman’s construction of the Hodge star on Lipschitz Riemannian manifolds \cite{Hodge_on_Lip_mfds_Teleman_83}, the metric determines, pointwise almost everywhere on $X^*$, a Hodge star map in each degree. Since the Hodge star is pointwise isometric, it defines a unitary map on $L^2$ forms,
$$
*_{k}\colon\Omega^k_{L^2}(X)\rightarrow \Omega^{n-k}_{L^2}(X).
$$
The remaining argument identifies how this unitary Hodge star map interacts with the strong and weak closed extensions of the exterior derivative. We will prove the equality of domains under this Hodge star map. 

Let $\eta\in \Dom((d^{\strong}_{L,k})^*)$. By definition there is a form $h\in\Omega_{L^2}^k(X)$, such that $\langle dw, \eta\rangle_{L^2}=\langle w,h\rangle_{L^2}$ for all $w\in \Dom(d^{\strong}_{L,k}),$ and in particular for every $w\in \Omega_{\Lip}^k(X)$. One defines $(d^{\strong}_{L,k})^*\eta :=h$. Thus, using the Hodge star from the Lipschitz manifold, we have 
$$
\int_{X^*} dw\wedge*_{k+1}\eta=\int_{X^*}w\wedge*_kh,
$$
for every $w\in\Omega_{\Lip}^k(X)$. Note that this is the definition of $*_{k+1}\eta \in \Dom(d^{\weak}_{L,n-k-1})$, with $d^{\weak}_{L,n-k-1} (*_{k+1}\eta) = (-1)^{k+1} *_k h$. This proves the first containment.

Conversely, let $\theta \in \Dom(d_{L,n-k-1}^{\weak})$. As $*_{k+1}$ is unitary, there exists a unique $\eta\in \Omega_{L^2}^{k+1}(X)$ such that $*_{k+1}\eta=\theta$. Define $h:= (-1)^{k+1} *_{k}^{-1} d^{\weak}_{L,n-k-1}(*_{k+1}\eta).$ By definition of the weak extension, for all $a\in \Omega^{k}_{\Lip}(X),$
$$
\int_{X^*}da\wedge*_{k+1}\eta = \int_{X^*}a\wedge*_kh,
$$
that is, $\langle da,\eta\rangle=\langle a,h\rangle$.

Fix some $w\in \Dom(d_{L,k}^{\strong})$. Then there exists $w_j \rightarrow w$, and $dw_j\rightarrow d^{\strong}_{L,k}w$ in $L^2$, with each $w_j \in \Omega_{\Lip}^k(X)$. Thus, for each $j$, $\langle dw_j,\eta\rangle = \langle w_j,h\rangle$. Passing to the limit, we see that $\langle d^{\strong}_{L,k}w,\eta\rangle=\langle w,h \rangle$. Thus $\eta\in \Dom((d^{\strong}_{L,k})^*)$. Furthermore, by definition of the adjoint, 
\begin{align*}
(d^{\strong}_{L,k})^*\eta &= h,\\
&= (-1)^{k+1}*_k^{-1} d_{L,n-k-1}^{\weak}(*_{k+1}\eta) \ .
\end{align*}
\end{proof}
 
\begin{remark}\label{Remark: Hodge star twists}
    In the case when $(X,d)$ is non-orientable, then following the conventions set in section \ref{Subsection: Prelim-Lott}, we only consider spaces without boundary. In this case, the Hodge star map above is understood as 
    $$
*_k \colon \Omega_{L^2}^k(X;E) \rightarrow \Omega_{L^2}^{n-k}(X;E \otimes \mathcal{O}),
    $$
    where $E\in \{\mathbb{R}, \mathcal{O}\}$ and $\mathcal{O} \otimes \mathcal{O} \cong \mathbb{R}$. That is, it maps ordinary forms to forms with coefficients in the orientation line bundle $\mathcal{O}$, and $\mathcal{O}$-valued forms to ordinary forms. All applications which use Theorem~\ref{Theorem: Hodge Star}, in the non-orientable case, are understood to be with the change of coefficients seen here.
\end{remark}

\begin{corollary}\label{Cor: corrospondence between weak and strong in complementary degrees}
    Let $(X,d)$ be a compact, $n$-dimensional Alexandrov space. Then for $0\leq k \leq n$, the Hodge star map induces a unitary equivalence
    $$
\Delta_{L,k}^{abs,\strong} \cong \Delta_{L,n-k}^{abs,\weak} .
    $$
\end{corollary}
\begin{proof}
Via Theorem~\ref{Theorem: Hodge Star}, we have
$$    *_{k+1}\Dom\bigl((d^{\strong}_{L,k})^*\bigr) = \Dom\bigl(d^{\weak}_{L,n-k-1 }\bigr).
$$
and
$
(d_{L,k}^{\strong})^*=\pm*_k^{-1} d_{L,n-k-1}^{\weak}*_{k+1}$. Taking Hilbert space adjoints, we get 
$d_{L,k}^{\strong}=\pm*_{k+1}^{-1} (d_{L,n-k-1}^{\weak})^**_{k}$ and $*_{k}\operatorname{Dom}\bigl(d^{\strong}_{L,k}\bigr) = \operatorname{Dom}\bigl((d^{\weak}_{L,n-k-1})^*\bigr)$. Thus, we have that 
$$
*_{k}(\Dom(Q_{L,k}^{abs,\strong})) =\Dom(Q_{L,n-k}^{abs,\weak}),
$$
and for any $w \in \Dom(Q_{L,k}^{abs,\strong})$,
\begin{align*}
Q_{L,k}^{abs,\strong}(w) &= ||d_{L,k}^{\strong}w||^2+||(d_{L,k-1}^{\strong})^*w||^2, \\
&= ||(d_{L,n-k-1}^{\weak})^* *_kw||^2+||d_{L,n-k}^{\weak}*_kw||^2, \\
&= Q_{L,n-k}^{abs,\weak}(*_kw).
\end{align*}
By the uniqueness of the non-negative self-adjoint operator associated with a closed quadratic form, then we obtain the unitary equivalence.
    
The cases $k=0$ and $k=n$ are handled by the conventions $d^{\strong}_{L,n}=(d^{\strong}_{L,-1})^*=0$ and  $d^{\weak}_{L,n}=(d^{\weak}_{L,-1})^*=0$.
\end{proof}

Again, as for Theorem~\ref{Theorem: Hodge Star}, on a non-orientable space one would need to account for the orientation twist, see Remark~\ref{Remark: Hodge star twists}. In this case, one would instead have the identification 
$$
\Delta_{L,k}^{\mathrm{abs,\strong}}(X; E)
\cong
\Delta_{L,n-k}^{\mathrm{abs,\weak}}(X;\mathcal{O} \otimes E),
$$
for $E\in\{\mathbb{R},\mathcal{O}\}$. Before proving Theorem~\ref{Theorem: intersection-homology Hodge theorem}, we will need the following lemma. This statement is a direct application of Theorem~\ref{Theorem: Hodge Star} and \cite[Corollary 5.17]{Lott_eigenvalues_18}.

\begin{lemma}\label{Lemma: closed image}
    Let $(X,d)$ be a compact $n$-dimensional Alexandrov space. Then $\mathrm{Im}(d_{L,k}^{\strong})$ is closed, for $k=0,...,n$.
\end{lemma}
\begin{proof}
Fix $k\in\{0,\ldots,n-1\}$. By \cite[Corollary 5.17]{Lott_eigenvalues_18}, the image of $d^{\mathrm{wk}}_{L,n-k-1}$ is closed. By the Hodge star theorem,
\[
\bigl(d^{\mathrm{st}}_{L,k}\bigr)^*
    =\pm *^{-1}_{k}\,d^{\mathrm{wk}}_{L,n-k-1}\,*_{k+1}.
\]
Since the Hodge star maps are unitary, it follows that $\operatorname{Im}\bigl((d^{\mathrm{st}}_{L,k})^*\bigr)$ is closed. The operator $d^{\mathrm{st}}_{L,k}$ is closed and densely defined, so the closed-range theorem \cite[Theorem 5.13]{Kato-pert-lin-ops-66} implies that $\operatorname{Im}(d^{\mathrm{st}}_{L,k})$ is closed. Finally, $d^{\mathrm{st}}_{L,n}=0$, and hence $\operatorname{Im}(d^{\mathrm{st}}_{L,n})$ is closed.
\end{proof}

\begin{proof}[Proof of Theorem~\ref{Theorem: intersection-homology Hodge theorem}]
For $i\in\{\mathrm{st},\mathrm{wk}\}$, the standard Hodge decomposition for the corresponding closed Hilbert complex gives
\[
\Omega^k_{L^2}(X)
=
{\operatorname{Im}(d^i_{L,k-1})}
\oplus\ker\Delta^{\mathrm{abs},i}_{L,k}
\oplus{\operatorname{Im}\bigl((d^i_{L,k})^*\bigr)};
\]
see \cite{Bruning_Lesch_92}. After quotienting by $\operatorname{Im}(d^i_{L,k-1})$, the quotient Hilbert space is identified with the sum of the harmonic and coexact summands. 
As the range is closed in both the weak \cite[Corollary 5.17]{Lott_eigenvalues_18} and strong framework, Lemma~\ref{Lemma: closed image},
\[
\ker d^i_{L,k}
=
{\operatorname{Im}\bigl((d^i_{L,k})^*\bigr)}^\perp,
\]
the quotient energy $Q^{q,i}_{L,k}([\omega])=\|d^i_{L,k}\omega\|^2$ vanishes precisely on the harmonic summand. Hence
\[
\ker\Delta^{q,i}_{L,k} \cong \ker \Delta^{\mathrm{abs},i}_{L,k}.
\]

Lott's intersection-homology theorem \cite[Theorem~1.16]{Lott_eigenvalues_18}, gives
\[
\ker\Delta^{q,\mathrm{wk}}_{L,k}
\cong IH^{\mathrm{GM},\bar p}_{n-k}(X;\mathbb R).
\]
Consequently,
\[
\ker\Delta^{\mathrm{abs,wk}}_{L,k}
\cong IH^{\mathrm{GM},\bar p}_{n-k}(X;\mathbb R).
\]
Thanks to Corollary~\ref{Cor: corrospondence between weak and strong in complementary degrees}, $\Delta^{\mathrm{abs,st}}_{L,k}$ is unitarily equivalent to $\Delta^{\mathrm{abs,wk}}_{L,n-k}$. Therefore,
\begin{align*}
\ker\Delta^{\mathrm{abs,st}}_{L,k}
&\cong IH^{\mathrm{GM},\bar p}_{n-(n-k)}(X;\mathbb R) \\
&=IH^{\mathrm{GM},\bar p}_k(X;\mathbb R).
\end{align*}
The abstract-quotient identification gives the result for $\Delta^{q,\mathrm{st}}_{L,k}$, while Theorem~A and Theorem~\ref{Theorem: Equivillence of quotient Laplacians} give the corresponding results for $\Delta^{\mathrm{abs,st}}_{G,k}$ and $\Delta^{q,\mathrm{st}}_{G,k}$.
\end{proof}

\begin{remark}
    In the non-orientable case, Lott’s theorem identifies the kernel of the ordinary weak quotient Laplacian with intersection homology having coefficients in the orientation line bundle $\mathcal O$. The proof above, in the non-orientable setting, obtains that $\ker\Delta^{\mathrm{abs,\weak}}_{L,k}(X;\mathbb{R}) \cong IH^{\mathrm{GM},\bar p}_{n-k}(X;\mathcal{O})$. For the strong abstract Hodge Laplacian acting on ordinary forms, we have 
    \begin{align*}
\ker\Delta^{\mathrm{abs,st}}_{L,k}(X;\mathbb R),
&\cong
\ker\Delta^{\mathrm{abs,wk}}_{L,n-k}(X;\mathcal O),\\
&\cong
IH_k^{\mathrm{GM},\bar p}(X;\mathcal O\otimes\mathcal O),\\
&\cong IH_k^{\mathrm{GM},\bar p}(X;\mathbb R).
   \end{align*}
Thus, for $\Delta_{L,k}^{\mathrm{abs},\strong}$ Theorem C retains ordinary real coefficients in the non-orientable case.
\end{remark}

As intersection homology is a topological invariant, one naturally obtains the following corollary.

\begin{proof}[Proof of Corollary \ref{cor: kernel-stability}]
Perelman's stability theorem implies that $X_i$ is homeomorphic to $X$ for all sufficiently large $i$; see \cite{Perelman-SCBB_2_94, Kapovitch-07}. As intersection homology is a topological invariant \cite[Theorem 5.5.1]{Friedman-20}, the result follows from Theorem~\ref{Theorem: intersection-homology Hodge theorem}.
\end{proof}

On a smooth, closed Riemannian manifold, it is known that the strong and weak Laplacians agree \cite{Gaffney-54}. With boundary however, the strong Laplacian is associated to the Laplacian with absolute (Neumann) boundary conditions, and the weak is associated to relative (Dirichlet) boundary conditions. Since \cite{Lott_eigenvalues_18} studies the weak extension, it is natural to ask whether, for a closed Alexandrov space, the strong and weak Laplacians agree. We provide an example demonstrating that this is not the case, and the singular setting is more delicate than the smooth one. Unlike for a closed Riemannian manifold, a closed Alexandrov space may contain singularities, which act like an ideal boundary, as one is using the incomplete Lipschitz Riemannian manifold to define the set $\Omega_{L^2}^k(X)$.

\begin{thm}
\label{Theorem: susp CP^2}
There exists a closed $5$-dimensional Alexandrov space $(X,d)$ such that
\begin{enumerate}
    \item[(1)]$\dim\ker\Delta^{\mathrm{abs,st}}_{L,2}  \neq \dim\ker\Delta^{\mathrm{abs,wk}}_{L,2}$;
    \item[(2)] $\dim\ker\Delta^{q,\mathrm{st}}_{L,2} \neq \dim\ker\Delta^{q,\mathrm{wk}}_{L,2}$.
\end{enumerate}
\end{thm}

\begin{proof} We will prove (1) and (2) simultaneously.

Let $Y=\mathbb{CP}^2$ with the Fubini--Study metric that has diameter $\frac{\pi}{2}$, and let $X=\Sigma Y$ be its spherical suspension, which is an Alexandrov space of curvature bounded below by 1. For the upper-middle perversity, $\bar p(5)=2$. The intersection-homology suspension formula \cite[Theorem~4.4.21]{Friedman-20} gives
\[
IH^{\mathrm{GM},\bar p}_k(X;\mathbb R)
\cong
\begin{cases}
H_k(\mathbb{CP}^2;\mathbb R), & k<2,\\
0, & k=2,\\
\widetilde H_{k-1}(\mathbb{CP}^2;\mathbb R), & k>2.
\end{cases}
\]
It follows that $IH^{\mathrm{GM},\bar p}_2(X;\mathbb R)=0$ and $ IH^{\mathrm{GM},\bar p}_3(X;\mathbb R)
\cong\mathbb R$. Theorem~\ref{Theorem: intersection-homology Hodge theorem} therefore gives
\[
\dim\ker\Delta^{\mathrm{abs,st}}_{L,2}
=\dim\ker\Delta^{q,\mathrm{st}}_{L,2}=0.
\]
On the other hand, Lott's weak intersection-homology theorem and the abstract-quotient kernel identification give
\[
\dim\ker\Delta^{\mathrm{abs,wk}}_{L,2}
=\dim\ker\Delta^{q,\mathrm{wk}}_{L,2}
=\dim IH^{\mathrm{GM},\bar p}_3(X;\mathbb R)=1.
\]
Thus the strong and weak abstract Laplacians are not unitarily equivalent, and neither are the strong and weak quotient Laplacians, proving (1) and (2).
\end{proof}

\begin{remark}
    In the classical theory on stratified spaces, the distinction between minimal and maximal extensions is closely related to the Witt condition and the theory of ideal boundary conditions; see \cite{Albin-Leichtnam-Mazzeo-Piazza-18}. This provides useful context for Theorem~\ref{Theorem: susp CP^2}, although the strong and weak extensions considered here should not in general be identified with those classical extensions; recall Example~\ref{Example: min/max weak/strong}.
\end{remark}

\section{Discrete spectrum}
This section will culminate in the proof of Theorem~\ref{Theorem: Discrete spectrum for abstract Laplacian} and Corollary \ref{Corollary: Discrete spectrum for Laplacian}. To do so, we will draw from the work on the weak extension by Lott \cite{Lott_eigenvalues_18}. We use Theorem~\ref{Theorem: Hodge Star} to prove compactness of the resolvent for the strong quotient Laplacians, and hence, by Theorem~\ref{Theorem: Equivillence of quotient Laplacians}, for Gigli’s strong quotient Laplacian. The argument is a duality argument. Theorem~\ref{Theorem: Hodge Star} identifies the adjoint of the strong extension with the weak extension in the complementary degree. Thus the strong quotient problem can be transported, via the Hodge star, into the setting of Lott’s weak complex. We use the Hilbert-complex Hodge decomposition to split the relevant weak closed subspace into its harmonic part and its exact part. The harmonic part gives the zero eigenspace and we show this is finite-dimensional. On the exact part, the transported quadratic form is controlled by the weak complex, where Lott’s compactness result applies \cite[Proposition 5.18]{Lott_eigenvalues_18}. This gives compactness on the positive spectral part.

\begin{thm}\label{Theorem: Discrete spectrum for strong Laplacian}
    Let $(X,d)$ be a compact, $n$-dimensional Alexandrov space. Then for $k\in \{0,1,...,n\}$
    $$
(I+\Delta_{G,k}^{q,\strong})^{-1} \mathrm{\  is \  compact.}
    $$
\end{thm}
\begin{proof} We first handle for when $1\leq k \leq n-1$, and then the cases $k=0$, $k=n$.
$1\leq k \leq n-1$:  The strong quotient Hilbert space is 
$$
H_k^{\strong} = \Omega_{L^2}^k(X) / \Ima(d_{L,k-1}^{\strong}).
$$
By Lemma~\ref{Lemma: closed image}, the image is closed and we see that 
$$
H_k^{\strong}\cong \ker((d_{L,k-1}^{\strong})^*),
$$
and the quadratic form $Q_{L,k}^{q,\strong}(w)=||d_{L,k}^{\strong}w||^2$ is defined on $\Dom(d_{L,k}^{\strong})\cap 
\ker((d_{L,k-1}^{\strong})^*).$ 

Again, by the Hodge star theorem, for $w\in \Omega_{L^2}^k(X)$, then $w\in \ker((d_{L,k-1}^{\strong})^*)$ if and only if $d_{L,n-k}^{\weak}(*_kw)=0$. That is, we have  $H_k^{\strong} \cong \ker(d_{L,n-k}^{\weak}).$ Thus, we have translated the strong problem into a weak one. Hodge decomposition gives
$$
\ker(d_{L,n-k}^{\weak}) = \Ima(d_{L,n-k-1}^{\weak}) \oplus H_{n-k}^{\weak},
$$
where one can write $H_{n-k}^{\weak}= \ker(d_{L,n-k}^{\weak})\cap \ker((d_{L,n-k-1}^{\weak})^*)$, see \cite{Bruning_Lesch_92}.

Now consider the zero eigenspace of Lott's strong quotient Laplacian, and using a similar decomposition as above, 
$$
\ker \Delta_{L,k}^{q,\strong} = \ker(d_{L,k}^{\strong}) \cap \ker((d_{L,k-1}^{\strong})^*).
$$ 
By the Hodge star theorem, we see that 
\begin{equation*}
*_k(\ker \Delta_{L,k}^{q,\strong}) = \ker(d_{L,n-k}^{\weak}) \cap \ker((d_{L,n-k-1}^{\weak})^*) \cong H^{\weak}_{n-k}.
\end{equation*}
By \cite[Corollary 5.16]{Lott_eigenvalues_18}, $\dim H_{n-k}^{\weak} < \infty$, thus $\dim \ker \Delta_{L,k}^{q,\strong} < \infty$. Therefore, on the zero eigenspace, the resolvent is compact.

We now consider the positive part, which under the Hodge-star identification corresponds to
$\Ima(d^{\weak}_{L,n-k-1 })$. On $\Ima(d^{\weak}_{L,n-k-1 })$, the transported quadratic form is given by 
$$
\theta\mapsto \|(d^{\weak}_{L,n-k-1 })^*\theta\|^2,
$$
and hence the associated self-adjoint operator is $d^{\weak}_{L,n-k-1 }(d^{\weak}_{L,n-k-1 })^*$. Thanks to Lott's compactness result \cite[Proposition 5.18]{Lott_eigenvalues_18}, the inverse of
$$
d^{\weak}_{L,n-k-1 }\colon\Dom(d^{\weak}_{L,n-k-1 })\cap \ker(d^{\weak}_{L,n-k-1 })^\perp \rightarrow \Ima(d^{\weak}_{L,n-k-1 })
$$
is compact (note we intersect with $\ker(d^{\weak}_{L,n-k-1 })^\perp$ to ensure the inverse is well defined). Since $\Ima(d^{\weak}_{L,n-k-1 })$ is closed, the standard correspondence between $(d^{\weak}_{L,n-k-1 })^*d^{\weak}_{L,n-k-1 }$ and $d^{\weak}_{L,n-k-1 }(d^{\weak}_{L,n-k-1 })^*$ implies that $(d^{\weak}_{L,n-k-1 }(d^{\weak}_{L,n-k-1 })^*)^{-1}$ is compact on $\Ima(d^{\weak}_{L,n-k-1 })$ \ \cite[334-335]{Kato-pert-lin-ops-66}.  Transporting this compactness statement back through the Hodge-star isomorphism, Theorem~\ref{Theorem: Hodge Star}, gives compact resolvent for the positive part of $\Delta^{q,\strong}_{L,k}$. Together with the finite-dimensionality of the zero eigenspace, it follows that $(I+\Delta^{q,\strong}_{L,k})^{-1}$ is compact.

For the case $k=0$, note that we have 
$H^{\strong}_0=\Omega^0_{L^2}(X)$, and under the Hodge star this is identified with $\ker(d^{\weak}_{L,n })=\Omega^n_{L^2}(X),$ since $d^{\weak}_{L,n }=0$. The weak Hodge decomposition gives
$$
\Omega^n_{L^2}(X)
=
{\Ima}(d^{\weak}_{L,n-1 })
\oplus H^{\weak}_{n },
$$
and the same compactness argument applies to the exact summand ${\Ima}(d^{\weak}_{L,n-1 })$, while $H^{\weak}_{n }$ is finite-dimensional \cite[Corollary 5.16]{Lott_eigenvalues_18}.

For $k=n$, note that $Q_{L,n}^{q,\strong}([w]) =0$, thus we must show $\dim H_n^{\strong} < \infty$. Using an identical argument as above, we see that 
$ \dim H_n^{\strong} = \dim \ker(d_{L,0}^{\weak}) = \dim H^{\weak}_{0}$. Again, by \cite[Corollary 5.16]{Lott_eigenvalues_18}, we see that $\dim H^{\weak}_{0} < \infty$.

Finally, applying Theorem~\ref{Theorem: Equivillence of quotient Laplacians} to each of the cases above, one obtains the result for Gigli's strong quotient Laplacian and thus proves the theorem.
\end{proof}
 
We now move on to prove Theorem~\ref{Theorem: Discrete spectrum for abstract Laplacian}. This proof will combine Theorem~\ref{Theorem: Discrete spectrum for strong Laplacian}, and some Hodge decomposition theory \cite{Bruning_Lesch_92}. Decomposing the forms into the harmonic, exact and coexact settings, we deal with these three settings separately, proving that the strong abstract Hodge Laplacian has compact resolvent. 

\begin{proof}[Proof of Theorem~\ref{Theorem: Discrete spectrum for abstract Laplacian}]
Fix $k\in\{0,...,n\}$, and set $\mathcal H_k:=L^2(\Lambda^kT^*X)$. Recall the convention $d_{G,-1}=0$ and $d_{G,n}=0$. By Lemma~\ref{Lemma: closed image}, $\Ima(d^{\strong}_{L,r})$ is closed for every $r=0,...,n$. By Lemma~\ref{Lemma: images agree k} and the unitarity of $I_{r+1}$, it follows that $\Ima(d_{G,r})$ is closed for every $r=0,...,n-1$. Hence the Hilbert-complex Hodge decomposition gives
$$
\mathcal H_k
=
\Ima(d_{G,k-1})
\oplus
\mathcal H^k_G
\oplus
\Ima(d^*_{G,k}), \ \text{ and } \
\mathcal H^k_G
=
\ker(d_{G,k})\cap\ker(d^*_{G,k-1}).
$$
Note that $\Ima(d_{G,k-1})=0$ if $k=0$, and $\Ima(d^*_{G,k})=0$ if $k=n$. Since $\Ima(d_{G,k-1})$ is closed, the quotient space $L^2(\Lambda^kT^*X)/\Ima(d_{G,k-1})$ is naturally identified with $\ker(d^*_{G,k-1})$. Under this identification, the kernel of the quotient Laplacian is
$$
\ker(\Delta^{q,\strong}_{G,k})
=
\ker(d_{G,k})\cap\ker(d^*_{G,k-1})
=
\mathcal H^k_G.
$$
By Theorem~\ref{Theorem: Discrete spectrum for strong Laplacian}, $(I+\Delta^{q,\strong}_{G,k})^{-1}$ is compact. In particular, $\mathcal H^k_G$ is finite-dimensional.

We now control the two non-zero summands. On the coexact summand $\Ima(d^*_{G,k})$, the abstract Hodge Laplacian is $d^*_{G,k}d_{G,k}$, which is unitarily equivalent to the positive part of the quotient $k$-Laplacian. Hence this part has compact resolvent by Theorem~\ref{Theorem: Discrete spectrum for strong Laplacian}.

On the exact summand $\Ima(d_{G,k-1})$, which is absent if $k=0$, the abstract Hodge Laplacian is $d_{G,k-1}d^*_{G,k-1}$. For $k\geq 1$, set $T=d_{G,k-1}$. Now, by the correspondence between $T^*T$--$TT^*$ for closed densely defined operators with closed range, the non-zero spectrum of $TT^*$ on $\Ima(T)$ agrees, including multiplicities, with the non-zero spectrum of $T^*T$ on $\Ima(T^*)$ \cite[334-335]{Kato-pert-lin-ops-66} (see also \cite{Bruning_Lesch_92}, or \cite[Section 2.2]{Fries-Goffeng-Miranda}). Thus the non-zero spectrum of $d_{G,k-1}d^*_{G,k-1}$ on $\Ima(d_{G,k-1})$ agrees with the non-zero spectrum of $d^*_{G,k-1}d_{G,k-1}$ on $\Ima(d^*_{G,k-1})$. The latter operator is the positive part of the quotient $(k-1)$-Laplacian, and so has compact resolvent by Theorem~\ref{Theorem: Discrete spectrum for strong Laplacian}.

Therefore, in the decomposition
$$
\mathcal H_k
=
\Ima(d_{G,k-1})
\oplus
\mathcal H^k_G
\oplus
\Ima(d^*_{G,k}),
$$
the harmonic summand is finite-dimensional, and the exact and coexact summands have compact resolvent; the exact summand is absent when $k=0$, the coexact when $k=n$. It follows that the abstract Hilbert-complex Hodge Laplacian associated to the closed quadratic form $Q^{\mathrm{abs},\strong}_{G,k}(w) = \|d_{G,k}w\|^2+\|d^*_{G,k-1}w\|^2$, with $\Dom(Q^{\mathrm{abs},\strong}_{G,k}) =\Dom(d_{G,k})\cap \Dom(d^*_{G,k-1})$, has compact resolvent. Finally, applying Theorem~\ref{Theorem: Equivillence of full abstract hodge laplacians} provides the result.
\end{proof}

The strong abstract Hodge Laplacian $\Delta^{abs, \strong}_{G,k}$ and Gigli's Hodge Laplacian $\Delta_{H,k}$ are both associated to the same quadratic expression,
$$
\|d_{G,k}\omega\|^2_{L^2(\Lambda^{k+1}T^*X)}
+
\|d^*_{G,k-1}\omega\|^2_{L^2(\Lambda^{k-1}T^*X)},
$$
and the same norm. However, Gigli's Hodge Laplacian is defined using the possibly smaller form domain $H^{1,2}_H(\Lambda^kT^*X)$. The following argument accounts for this, and hence proves Corollary~\ref{Corollary: Discrete spectrum for Laplacian}.

\begin{proof}[Proof of Corollary~\ref{Corollary: Discrete spectrum for Laplacian}]
Gigli's Hodge Laplacian $\Delta_{H,k}$ is associated to the same quadratic expression, but with form domain $H^{1,2}_H(\Lambda^kT^*X)$. Since $H^{1,2}_H(\Lambda^kT^*X)$ is continuously included in $\Dom(d_{G,k})\cap \Dom(d^*_{G,k-1})$, and since the embedding $\Dom(d_{G,k})\cap \Dom(d^*_{G,k-1})\hookrightarrow L^2(\Lambda^kT^*X)$ is compact, the embedding $H^{1,2}_H(\Lambda^kT^*X) \hookrightarrow L^2(\Lambda^kT^*X)$
is compact. Hence $\Delta_{H,k}$ has compact resolvent, and therefore discrete spectrum, for every $k=0,...,n$.
\end{proof}
 
\section{Eigenvalue bounds}

In this section, we will prove estimates on different eigenvalues of the Hodge Laplacians, first bounds from above, and then bounds from below. To do this, we prove the bounds for the strong quotient Laplacian. We shall combine results from \cite{Lott_eigenvalues_18}, and the previous sections.

By Theorem~\ref{Theorem: Discrete spectrum for strong Laplacian}, we know that the strong quotient $k$-Laplacian has a discrete spectrum, on a compact Alexandrov space $(X,d)$, for $k=0,...,n$. As in \cite{Lott_eigenvalues_18}, for $k<n$ we define the \textit{$j$-th positive eigenvalue}, counted with multiplicity, of the strong quotient $k$-Laplacian $\Delta_{L,k}^{q,\strong}$ to be 
    \begin{equation}\label{Equation: min-max eigenvalue definition for quotient eigenvalues}
\lambda_{j}(\Delta_{L,k}^{q,\strong}) = \inf_{V_{k,j}} \ \sup_{0\neq [\psi]\in V_{k,j}} \frac{||d_{L,k}^{\strong}\psi||^2_{L^2}}{||[\psi]||^2_{\Omega_{L^2}^k(X)/\ker(d_{L,k}^{\strong})}},
    \end{equation}
where $V_{k,j}$ ranges over the $j$-dimensional subspaces of $\Dom(d_{L,k}^{\strong})/\ker(d_{L,k}^{\strong})$. By Theorem~\ref{Theorem: Equivillence of quotient Laplacians} and Theorem~\ref{Theorem: Equivillence of full abstract hodge laplacians}, the statements below can be stated for either RCD framework, restricted to Alexandrov spaces, or via the construction by Lott \cite{Lott_eigenvalues_18}. Let us first prove the following proposition.

\begin{prop}\label{Prop: positive spectral eqivillence as sets}
    Let $(X,d)$ be a compact $n$-dimensional Alexandrov space. Then for $k\in \{0,...,n-1\}$
    $$
\Spec_{>0}(\Delta_{L,k}^{q,\strong}) = \Spec_{>0}(\Delta_{L,n-k-1}^{q,\weak}),
    $$
    with multiplicities.
\end{prop}
\begin{proof}
    This statement is an immediate consequence of the proof of Theorem~\ref{Theorem: Discrete spectrum for strong Laplacian}. More precisely, it is the argument given for the positive summand of the Hodge decomposition.
\end{proof}

\begin{lemma}\label{Lemma: Eigenvalue bounds for quotient}
    Let $(X,d)$ be a compact, connected, $n$-dimensional Alexandrov space of curvature bounded below by $\kappa$, volume bounded below by $v>0$ and diameter bounded above by $1$. Then there exists a constant $C(n,\kappa,v)<\infty$, such that for any $k=0,...,n-1$, and $j\in \mathbb{N}$, we have 
    $$
\lambda_{j}(\Delta_{L,k}^{q,\strong}) \leq C(n,\kappa,v)j^{\frac{2}{n}}.
    $$
\end{lemma}
\begin{proof}
    Using Lott's result \cite[Proposition 4.7]{Lott_eigenvalues_18}, and combining this with Proposition~\ref{Prop: positive spectral eqivillence as sets}, then one obtains the same bounds.
\end{proof}

Theorem~\ref{Theorem: Eigenvalue bounds} is an immediate consequence of Theorem~\ref{Theorem: Discrete spectrum for strong Laplacian}, combined with Lemma~\ref{Lemma: Eigenvalue bounds for quotient} and parts of the proof of Theorem~\ref{Theorem: Discrete spectrum for abstract Laplacian}. Indeed, the aspect of the proof needed from Theorem~\ref{Theorem: Discrete spectrum for abstract Laplacian}, is that the positive spectrum of the abstract full Hodge Laplacian $\Delta_{G,k}^{abs, \strong}$ can be written as a union of the positive spectrum appearing in the quotient Laplacians, on $k$ and $(k-1)$-forms, more precisely,
\begin{equation}\label{Equation: Spectral union}
\mathrm{Spec}_{>0}(\Delta_{G,k}^{abs,\strong})= \mathrm{Spec}_{>0}(\Delta_{G,k}^{q,\strong}) \  \bigsqcup \ \mathrm{Spec}_{>0}(\Delta_{G,k-1}^{q,\strong}),
\end{equation}
counted with multiplicities. Note, $\mathrm{Spec}_{>0}(\Delta_{G,k-1}^{q,\strong}) = \emptyset$ when $k=0$, and $\mathrm{Spec}_{>0}(\Delta_{G,k}^{q,\strong})=\emptyset$, for $k=n$. Note that the eigenvalues of the full strong abstract Laplacian are defined similarly to the quotient Laplacian, cf.\ \eqref{Equation: min-max eigenvalue definition for quotient eigenvalues}, however one uses both the $d$ and $d^*$ energy to do so.

\begin{proof}[Proof of Theorem~\ref{Theorem: Eigenvalue bounds}]
     Let \(C_0=C_0(n,\kappa,v)\) be the constant from Lemma~\ref{Lemma: Eigenvalue bounds for quotient}, which is independent of the degree. Suppose first that $k<n$. Since the positive spectrum of $\Delta^{\mathrm{abs,\strong}}_{G,k}$ contains the positive spectrum of $\Delta^{\mathrm{q,\strong}}_{G,k}$, counted with multiplicity, Lemma~\ref{Lemma: Eigenvalue bounds for quotient} gives
\[
\lambda_j\bigl(\Delta^{\mathrm{abs,\strong}}_{G,k}\bigr)
\leq
\lambda_j\bigl(\Delta^{\mathrm{q,\strong}}_{G,k}\bigr)
\leq
C_0j^{\frac{2}{n}}.
\]
When $k=n$, the positive spectrum of $\Delta^{\mathrm{abs,\strong}}_{G,n}$ is precisely the positive spectrum of $\Delta^{\mathrm{q,st}}_{G,n-1}$. Therefore, applying Lemma 6.2 in degree $n-1$, we again obtain
$$
\lambda_j\bigl(\Delta^{\mathrm{abs,st}}_{G,n}\bigr)
\leq C_0j^{\frac{2}{n}}.
$$
Appealing to Corollary~\ref{Cor: corrospondence between weak and strong in complementary degrees} and Theorem~\ref{Theorem: Equivillence of full abstract hodge laplacians} finishes the proof.
\end{proof}

\begin{proof}[Proof of Corollary \ref{Cor: Spectral gap for top forms}]
    First assume that the space is orientable. Recall that via Theorem~\ref{Theorem: Equivillence of full abstract hodge laplacians}, the unitary map $I_n\colon L^2(\Lambda^nT^*X)\rightarrow\Omega_{L^2}^n(X)$ provides $\Delta_{G,n}^{abs,\strong}\cong \Delta_{L,n}^{abs,\strong}$. As $X$ is assumed to be orientable, the line bundle is trivial, and therefore the Hodge star, Theorem~\ref{Theorem: Hodge Star}, gives that $*_n\colon \Omega_{L^2}^n(X)\rightarrow\Omega_{L^2}^0(X)$ is a unitary map. Recall from Corollary \ref{Cor: corrospondence between weak and strong in complementary degrees}, $\Delta_{L,n}^{abs,\strong} \cong \Delta_{L,0}^{abs,\weak}$ and  $\Delta_{L,n}^{abs,\weak} \cong \Delta_{L,0}^{abs,\strong}$.

    Via Proposition~\ref{Prop: G-L differentials k forms}, we see that $I_0(H_d^{1,2}(X))= \Dom(d_{L,0}^{\strong})$. With $H_d^{1,2}(X)=W^{1,2}(X)$, and $I_0$ identifying scalar functions, then we see that $\Dom(d_{L,0}^{\strong})=W^{1,2}(X)$.
    For the Laplacian on $0$-forms, compactly supported $\mathrm{DC}$ functions on $X^*$ are Lipschitz (extending by 0 if necessary). We have $\mathrm{DC}_0^1(X^*)\subseteq \Dom(d_{L,0}^{\weak})$ and thus $W^{1,2}(X) \subseteq \Dom(d_{L,0}^{\weak})$ via taking closures \cite[Theorem 1.1]{sob_lap_heat_alex_01}. Furthermore, $\Dom(d_{L,0}^{\weak}) \subseteq W^{1,2}(X)$. Indeed, for any $u \in \Dom(d_{L,0}^{\weak})$, testing against Lipschitz $(n-1)$-forms supported in charts, one sees that the distributional derivative agrees with the chart-wise derivative, and their $L^2$ norms agree. Thus \cite[Section 2.2]{Gigli--Kuwada--Ohta_13} gives $u \in W^{1,2}(X)$. As both the strong and weak differentials agree with the chart-wise differential, then we have $d_{L,0}^{\strong}=d_{L,0}^{\weak}$.

    Via uniqueness of self-adjoint non-negative operators we have $\Delta_{L,0}^{abs,\strong}= \Delta_{L,0}^{abs,\weak}$ in this setting. Moreover, the Laplacian $\Delta_{H,0}$ agrees with these operators in this setting. Appealing to \cite[Theorem 1.2]{Qian-Zhang-Zhu-13}, we obtain that 
    $$
    \lambda_1(\Delta_{L,0}^{abs,\weak}) \geq c(n,\kappa,D) >0.
    $$
    With the equivalences we have discussed above, this proves the first part of the statement.
    
    In the non-orientable setting, one can lift to the double cover $\pi\colon \widehat{X} \rightarrow X$; this space is an orientable, connected, closed Alexandrov space of curvature bounded below by $\kappa$ \cite{Harvey_Searle_orientation_17}. Any $n$-eigenform $w$ on $X$ of either abstract Hodge Laplacian on $X$, one lifts to $\pi^*w$, which is an eigenform with the same eigenvalue. One then applies the orientable case, and descends. In this case, the constant would be $c(n, \kappa,3D)$.

    Finally, for the second part of the statement, note that the form domain of $\Delta_{H,n}$ is contained in the form domain of $\Delta^{\mathrm{abs},\mathrm{st}}_{G,n}$. Hence the min-max principle gives
    $$ \mu_2(\Delta_{H,n})\geq\mu_2\big(\Delta^{\mathrm{abs},\mathrm{st}}_{G,n}\big)\geq\lambda_1\big(\Delta^{\mathrm{abs},\mathrm{st}}_{G,n}\big) \geq c(n,\kappa,D)>0.
    $$
    One may adjust the constant in the non-orientable setting.
\end{proof}

\begin{remark} (1) In the statement above, regarding the abstract Hodge Laplacian acting on $n$-forms, if one further assumes the space is orientable then $\dim \ker \Delta_{G,n}^{abs,\strong} = \dim \ker \Delta_{H,0}=1$ \cite{sob_lap_heat_alex_01}, e.g.\ consider the constant function. However, the bound for $\Delta_{H,n}$ is stated in terms of $\mu_2$, since we have not established that $\ker\Delta_{H,n}$ is non-trivial.

(2) As in degree zero, for a closed orientable Alexandrov space, the above shows that weak and strong Laplacians in this degree are unitarily equivalent, that is $\Delta_{L,n}^{abs,\strong}\cong \Delta_{L,n}^{abs,\weak}$.

(3) In the proof above, to obtain the bound on the first scalar eigenvalue, we used \cite[Theorem 1.2]{Qian-Zhang-Zhu-13}. One could have applied \cite[Corollary 7.1]{sob_lap_heat_alex_01}, however the constant would have further depended on a lower bound of the volume.
\end{remark}

The following corollary is an application of Corollary~\ref{cor: kernel-stability}, together with the inclusion of the domain $H_H^{1,2}(T^*X)$ into the larger form domain of $\Dom(d_{G,1})\cap \Dom(d^*_{G,0})$. One further needs that on a topological manifold, intersection homology coincides with singular homology \cite{Goresky+MacPherson_90}.

\begin{proof}[Proof of Corollary~\ref{Corollary: Honda-Mondino Conjecture 5.1 under lsc}]
    We know from Corollary~\ref{cor: kernel-stability}, that for sufficiently large $i$, 
    $$
b_1(X)=\dim \ker \Delta_{\ell,1}^{abs,\strong}(X) = \dim \ker \Delta_{\ell,1}^{abs,\strong}(M_i) = b_1(M_i).
    $$
    Furthermore, as $H_H^{1,2}(T^*X) \subseteq \Dom(d_{G,1})\cap \Dom(d^*_{G,0})$, 
    $$
    b_{H,1}(X) = \dim \ker \Delta_{H,1}(X) \leq \dim \ker \Delta_{\ell,1}^{abs,\strong}(X)=b_1(M_i).
    $$ Applying \cite[Proposition 5.2]{Mondino-Honda-26} concludes the proof.
\end{proof}

\begin{remark}
    One could define a notion of `\textit{strong Betti numbers}' defined as 
    $$
    b_k^{\strong}(X) := \dim \ker \Delta_{G,k}^{abs,\strong}.
    $$
    It is clear from Corollary~\ref{cor: kernel-stability} that these stabilise in the tail of a non-collapsed sequence of Alexandrov spaces with a uniform lower curvature bound.
    
    Further, note that the upper bound given above can be stated for any $k$ in this setting, that is under the assumptions of Corollary~\ref{Corollary: Honda-Mondino Conjecture 5.1 under lsc}, $b_{H,k}(X) \leq b_k(X)$. One could ask if the conjecture stated by Honda and Mondino \cite[Conjecture 5.1]{Mondino-Honda-26}, when one has a uniform lower bound on the sectional curvature could hold for any $k\in\{0,...,n\}$. To do this, it would suffice to prove \cite[Proposition 5.2]{Mondino-Honda-26} for general $k$-forms. 
\end{remark}
As noted in \cite{Mondino-Honda-26}, in the case $k=1$, the above Corollary~\ref{Corollary: Honda-Mondino Conjecture 5.1 under lsc} further solves conjecture stated in \cite[Conjecture 5]{Honda-Mondino-25} (see also \cite[Conjecture 2.6]{Mondino-Honda-26}), again in the setting of a uniform lower sectional curvature bound. The following statement is known for general $k$
as a consequence of bi-Lipschitz stability \cite{Mohammad-Alattar, Lebedeva2026}, see \cite[Proposition~5.7]{Mondino-Honda-26}. For stronger eigenvalue estimates, see also Lebedeva \cite[Section~11.6]{Lebedeva2026}. If one asks for two-sided sectional curvature bounds, then such statements are known for all $k$-forms \cite{Colbois-Courtois-90}. In general, one can not drop the dependency on volume \cite{Colbois-Courtois-90} nor the diameter condition, see \cite[Theorem 1.3]{Colette-Takahashi-25}.

\begin{corollary}\label{Corollary: Honda-Mondino Conjecture 2.6 under lsc}
    Let $(X,d)$ be a closed Riemannian $n$-manifold with diameter bounded above by D, volume bounded below by $v>0$ and sectional curvature bounded below by $-1$. Then 
    $$
    0<C(n,v,D) \leq \lambda_1(\Delta_{H,1})
    $$
    where $\lambda_1(\Delta_{H,1})$ is defined as the first positive eigenvalue of $\Delta_{H,1}$.
\end{corollary}

An alternative approach to Corollary 6.5, using
Corollary H, is indicated in the discussion following
\cite[Conjecture~5.1]{Mondino-Honda-26}. Using Corollary~\ref{Corollary: Honda-Mondino Conjecture 2.6 under lsc}, we obtain Corollary~\ref{Cor: torus rigidity}.

\begin{proof}[Proof of Corollary~\ref{Cor: torus rigidity}]

By Corollary~\ref{Corollary: Honda-Mondino Conjecture 2.6 under lsc}, there exists $c=c(n,-1,1,D,v)>0$ such that the first positive one-form eigenvalue of every closed Riemannian $n$-manifold $(M,g)$ with diameter bounded above by $D$, volume bounded below by $v$, sectional curvature bounded below by $-\delta$ is at least $c$. Choose $\delta<\min\{1,c\}$ sufficiently small for the results below to apply.

Since $\mu_n(\Delta_{H,1}(M))<\delta<c$, the first $n$ eigenvalues must vanish. Thus, by the Hodge theorem $b_1(M)\ge n$.
Now, for sufficiently small $\delta$, we have the bound $b_1(M)\le n$ \cite{Gromov-precompactness-81, Gallot-83}. Therefore, $b_1(M)=n$. The conclusion now follows from the torus almost-rigidity theorem \cite{Yamaguchi-1991, Cheeger-Colding-RCBBI-97}, taking $\delta$ sufficiently small in terms of $n,D$ and $\epsilon$ and (3) follows from \cite[Theorem A]{Carron-Mondello-Tewdrose-23}.
\end{proof}

\begin{remark} If we impose the sharper bound $\sec_M\ge0$, the conclusion strengthens to an isometry with a flat $n$-torus. Indeed, the preceding argument gives $b_1(M)=n$, and the result follows from Bochner's theorem \cite{Bochner-46} or \cite{Gigli-Rigoni-18}.
\end{remark}

\printbibliography

@unpublished{Perelman-SCBB_2_94,
  author = {Perelman, G.},
  title  = {Alexandrov's spaces with curvatures bounded from below {II}},
  note   = {Preprint},
  year   = {1991},
}

@article {Colding-Ricci-volume-convergence-97,
    AUTHOR = {Colding, Tobias H.},
     TITLE = {Ricci curvature and volume convergence},
   JOURNAL = {Ann. of Math. (2)},
  FJOURNAL = {Annals of Mathematics. Second Series},
    VOLUME = {145},
      YEAR = {1997},
    NUMBER = {3},
     PAGES = {477--501},
      ISSN = {0003-486X,1939-8980},
   MRCLASS = {53C21 (53C23)},
  MRNUMBER = {1454700},
MRREVIEWER = {Zhongmin\ Shen},
       DOI = {10.2307/2951841},
       URL = {https://doi.org/10.2307/2951841},
}

@article {Gigli-Rigoni-18,
    AUTHOR = {Gigli, Nicola and Rigoni, Chiara},
     TITLE = {Recognizing the flat torus among {$\mathrm{RCD}^*(0,N)$} spaces
              via the study of the first cohomology group},
   JOURNAL = {Calc. Var. Partial Differential Equations},
  FJOURNAL = {Calculus of Variations and Partial Differential Equations},
    VOLUME = {57},
      YEAR = {2018},
    NUMBER = {4},
     PAGES = {Paper No. 104, 39},
      ISSN = {0944-2669,1432-0835},
   MRCLASS = {53C21 (58A10)},
  MRNUMBER = {3814057},
MRREVIEWER = {Shouhei\ Honda},
       DOI = {10.1007/s00526-018-1377-z},
       URL = {https://doi.org/10.1007/s00526-018-1377-z},
}

@inproceedings {Petersen-Sprouse-01,
    AUTHOR = {Petersen, Peter and Sprouse, Chadwick},
     TITLE = {Eigenvalue pinching on {$p$}-forms},
 BOOKTITLE = {Proceedings of the {F}ifth {P}acific {R}im {G}eometry
              {C}onference ({S}endai, 2000)},
    SERIES = {Tohoku Math. Publ.},
    VOLUME = {20},
     PAGES = {139--145},
 PUBLISHER = {Tohoku Univ., Sendai},
      YEAR = {2001},
   MRCLASS = {53C20 (58J50)},
  MRNUMBER = {1864893},
MRREVIEWER = {Emmanuel\ Hebey},
}

@article {Cheeger-Colding-RCBBI-97,
    AUTHOR = {Cheeger, Jeff and Colding, Tobias H.},
     TITLE = {On the structure of spaces with {R}icci curvature bounded
              below. {I}},
   JOURNAL = {J. Differential Geom.},
  FJOURNAL = {Journal of Differential Geometry},
    VOLUME = {46},
      YEAR = {1997},
    NUMBER = {3},
     PAGES = {406--480},
      ISSN = {0022-040X,1945-743X},
   MRCLASS = {53C21 (53C20)},
  MRNUMBER = {1484888},
MRREVIEWER = {William\ P.\ Minicozzi, II},
       URL = {http://projecteuclid.org/euclid.jdg/1214459974},
}

@article {Bochner-46,
    AUTHOR = {Bochner, S.},
     TITLE = {Vector fields and {R}icci curvature},
   JOURNAL = {Bull. Amer. Math. Soc.},
  FJOURNAL = {Bulletin of the American Mathematical Society},
    VOLUME = {52},
      YEAR = {1946},
     PAGES = {776--797},
      ISSN = {0002-9904},
   MRCLASS = {53.0X},
  MRNUMBER = {18022},
MRREVIEWER = {S.\ B.\ Myers},
       DOI = {10.1090/S0002-9904-1946-08647-4},
       URL = {https://doi.org/10.1090/S0002-9904-1946-08647-4},
}

@article {Mondello-Mondino-Perales-22,
    AUTHOR = {Mondello, Ilaria and Mondino, Andrea and Perales, Raquel},
     TITLE = {An upper bound on the revised first {B}etti number and a torus
              stability result for {$\mathrm{RCD}$} spaces},
   JOURNAL = {Comment. Math. Helv.},
  FJOURNAL = {Commentarii Mathematici Helvetici. A Journal of the Swiss
              Mathematical Society},
    VOLUME = {97},
      YEAR = {2022},
    NUMBER = {3},
     PAGES = {555--609},
      ISSN = {0010-2571,1420-8946},
   MRCLASS = {53C23 (53C21)},
  MRNUMBER = {4468994},
MRREVIEWER = {Wei\ Zhao},
       DOI = {10.4171/cmh/540},
       URL = {https://doi.org/10.4171/cmh/540},
}

@article {Mondino-Wei-19,
    AUTHOR = {Mondino, Andrea and Wei, Guofang},
     TITLE = {On the universal cover and the fundamental group of an {${\mathrm
              RCD}^*(K,N)$}-space},
   JOURNAL = {J. Reine Angew. Math.},
  FJOURNAL = {Journal f\"ur die Reine und Angewandte Mathematik. [Crelle's
              Journal]},
    VOLUME = {753},
      YEAR = {2019},
     PAGES = {211--237},
      ISSN = {0075-4102,1435-5345},
   MRCLASS = {53C23 (57M10)},
  MRNUMBER = {3987869},
MRREVIEWER = {Luis\ Guijarro},
       DOI = {10.1515/crelle-2016-0068},
       URL = {https://doi.org/10.1515/crelle-2016-0068},
}

@article{Yamaguchi-1991,
  author  = {Yamaguchi, Takao},
  title   = {Collapsing and pinching under a lower curvature bound},
  journal = {Ann. of Math. (2)},
  volume  = {133},
  number  = {2},
  year    = {1991},
  pages   = {317--357},
  issn    = {0003-486X},
  doi     = {10.2307/2944340},
  url     = {https://doi.org/10.2307/2944340},
}

@article {Carron-Mondello-Tewdrose-23,
    AUTHOR = {Carron, Gilles and Mondello, Ilaria and Tewodrose, David},
     TITLE = {Torus stability under {K}ato bounds on the {R}icci curvature},
   JOURNAL = {J. Lond. Math. Soc. (2)},
  FJOURNAL = {Journal of the London Mathematical Society. Second Series},
    VOLUME = {107},
      YEAR = {2023},
    NUMBER = {3},
     PAGES = {943--972},
      ISSN = {0024-6107,1469-7750},
   MRCLASS = {53C21 (53C23 53C24)},
  MRNUMBER = {4555988},
MRREVIEWER = {Christian\ Rose},
       DOI = {10.1112/jlms.12704},
       URL = {https://doi.org/10.1112/jlms.12704},
}

@article {BGP_SCBB_1_92,
    AUTHOR = {Burago, Yu. and Gromov, M. and Perelman, G.},
     TITLE = {A. {D}. {A}leksandrov spaces with curvatures bounded below},
   JOURNAL = {Uspekhi Mat. Nauk},
  FJOURNAL = {Uspekhi Matematicheskikh Nauk},
    VOLUME = {47},
      YEAR = {1992},
    NUMBER = {2(284)},
     PAGES = {3--51, 222},
      ISSN = {0042-1316,2305-2872},
   MRCLASS = {53C21 (53C23)},
  MRNUMBER = {1185284},
MRREVIEWER = {Tadeusz\ Januszkiewicz},
       DOI = {10.1070/RM1992v047n02ABEH000877},
       URL = {https://doi.org/10.1070/RM1992v047n02ABEH000877},
}

@article {Otsu_Shioya_Riemm_structure_AlexSpaces_94,
    AUTHOR = {Otsu, Yukio and Shioya, Takashi},
     TITLE = {The {R}iemannian structure of {A}lexandrov spaces},
   JOURNAL = {J. Differential Geom.},
  FJOURNAL = {Journal of Differential Geometry},
    VOLUME = {39},
      YEAR = {1994},
    NUMBER = {3},
     PAGES = {629--658},
      ISSN = {0022-040X,1945-743X},
   MRCLASS = {53C23 (53C20)},
  MRNUMBER = {1274133},
MRREVIEWER = {Zhongmin\ Shen},
       URL = {http://projecteuclid.org/euclid.jdg/1214455075},
}

@article {sob_lap_heat_alex_01,
    AUTHOR = {Kuwae, Kazuhiro and Machigashira, Yoshiroh and Shioya,
              Takashi},
     TITLE = {Sobolev spaces, {L}aplacian, and heat kernel on {A}lexandrov
              spaces},
   JOURNAL = {Math. Z.},
  FJOURNAL = {Mathematische Zeitschrift},
    VOLUME = {238},
      YEAR = {2001},
    NUMBER = {2},
     PAGES = {269--316},
      ISSN = {0025-5874,1432-1823},
   MRCLASS = {58J60 (31C15 31C25 35K05 46E35 46N20 53C23 58J35)},
  MRNUMBER = {1865418},
MRREVIEWER = {Vadim\ A.\ Ka\u imanovich},
       DOI = {10.1007/s002090100252},
       URL = {https://doi.org/10.1007/s002090100252},
}

@article {DC-Strucuture,
    AUTHOR = {Perelman, G.},
     TITLE = {DC {S}tructure on {A}lexandrov spaces},
   JOURNAL = {preprint},
      YEAR = {1994},
       URL = {https://ncatlab.org/nlab/files/Perelman-DCSStructure.pdf},
}

@article {Cheeger_79,
    AUTHOR = {Cheeger, Jeff},
     TITLE = {On the spectral geometry of spaces with cone-like
              singularities},
   JOURNAL = {Proc. Nat. Acad. Sci. U.S.A.},
  FJOURNAL = {Proceedings of the National Academy of Sciences of the United
              States of America},
    VOLUME = {76},
      YEAR = {1979},
    NUMBER = {5},
     PAGES = {2103--2106},
      ISSN = {0027-8424},
   MRCLASS = {58G25 (58G10)},
  MRNUMBER = {530173},
MRREVIEWER = {J\'ozef\ Dodziuk},
       DOI = {10.1073/pnas.76.5.2103},
       URL = {https://doi.org/10.1073/pnas.76.5.2103},
}

@article {Cheeger_83,
    AUTHOR = {Cheeger, Jeff},
     TITLE = {Spectral geometry of singular {R}iemannian spaces},
   JOURNAL = {J. Differential Geom.},
  FJOURNAL = {Journal of Differential Geometry},
    VOLUME = {18},
      YEAR = {1983},
    NUMBER = {4},
     PAGES = {575--657},
      ISSN = {0022-040X,1945-743X},
   MRCLASS = {58G25 (57R20 58G11)},
  MRNUMBER = {730920},
MRREVIEWER = {J\'ozef\ Dodziuk},
       URL = {http://projecteuclid.org/euclid.jdg/1214438175},
}

@article {Petrunin_11,
    AUTHOR = {Petrunin, Anton},
     TITLE = {Alexandrov meets {L}ott-{V}illani-{S}turm},
   JOURNAL = {M\"unster J. Math.},
  FJOURNAL = {M\"unster Journal of Mathematics},
    VOLUME = {4},
      YEAR = {2011},
     PAGES = {53--64},
      ISSN = {1867-5778,1867-5786},
   MRCLASS = {53C23},
  MRNUMBER = {2869253},
MRREVIEWER = {Asuka\ Takatsu},
}

@article {Honda_Spec_Ricci_17,
    AUTHOR = {Honda, Shouhei},
     TITLE = {Spectral convergence under bounded {R}icci curvature},
   JOURNAL = {J. Funct. Anal.},
  FJOURNAL = {Journal of Functional Analysis},
    VOLUME = {273},
      YEAR = {2017},
    NUMBER = {5},
     PAGES = {1577--1662},
      ISSN = {0022-1236,1096-0783},
   MRCLASS = {53C20 (58J50)},
  MRNUMBER = {3666725},
MRREVIEWER = {Man\ Chun\ Leung},
       DOI = {10.1016/j.jfa.2017.05.009},
       URL = {https://doi.org/10.1016/j.jfa.2017.05.009},
}

@article {Lott_eigenvalues_18,
    AUTHOR = {Lott, John},
     TITLE = {Eigenvalue estimates and differential form {L}aplacians on
              {A}lexandrov spaces},
   JOURNAL = {Math. Ann.},
  FJOURNAL = {Mathematische Annalen},
    VOLUME = {371},
      YEAR = {2018},
    NUMBER = {3-4},
     PAGES = {1737--1767},
      ISSN = {0025-5831,1432-1807},
   MRCLASS = {58J50 (53C23 55N33 58C40)},
  MRNUMBER = {3831284},
MRREVIEWER = {Yaowen\ Li},
       DOI = {10.1007/s00208-018-1644-5},
       URL = {https://doi.org/10.1007/s00208-018-1644-5},
}

@book {Gigli_lectures_20,
    AUTHOR = {Gigli, Nicola and Pasqualetto, Enrico},
     TITLE = {Lectures on nonsmooth differential geometry},
    SERIES = {SISSA Springer Series},
    VOLUME = {2},
 PUBLISHER = {Springer, Cham},
      YEAR = {2020},
     PAGES = {xi+204},
      ISBN = {978-3-030-38612-2},
   MRCLASS = {53C23 (53-01 58J35)},
  MRNUMBER = {4321459},
MRREVIEWER = {Daniele\ Semola},
       DOI = {10.1007/978-3-030-38613-9},
       URL = {https://doi.org/10.1007/978-3-030-38613-9},
}

@article {Gigli--Kuwada--Ohta_13,
    AUTHOR = {Gigli, Nicola and Kuwada, Kazumasa and Ohta, Shin-Ichi},
     TITLE = {Heat flow on {A}lexandrov spaces},
   JOURNAL = {Comm. Pure Appl. Math.},
  FJOURNAL = {Communications on Pure and Applied Mathematics},
    VOLUME = {66},
      YEAR = {2013},
    NUMBER = {3},
     PAGES = {307--331},
      ISSN = {0010-3640,1097-0312},
   MRCLASS = {58J35 (35K08 53C23 60J45)},
  MRNUMBER = {3008226},
MRREVIEWER = {Andrew\ Bucki},
       DOI = {10.1002/cpa.21431},
       URL = {https://doi.org/10.1002/cpa.21431},
}

@article {Zhang_Zhu_10,
    AUTHOR = {Zhang, Hui-Chun and Zhu, Xi-Ping},
     TITLE = {Ricci curvature on {A}lexandrov spaces and rigidity theorems},
   JOURNAL = {Comm. Anal. Geom.},
  FJOURNAL = {Communications in Analysis and Geometry},
    VOLUME = {18},
      YEAR = {2010},
    NUMBER = {3},
     PAGES = {503--553},
      ISSN = {1019-8385,1944-9992},
   MRCLASS = {53C24 (53C21 53C23)},
  MRNUMBER = {2747437},
MRREVIEWER = {Harish\ Seshadri},
       DOI = {10.4310/CAG.2010.v18.n3.a4},
       URL = {https://doi.org/10.4310/CAG.2010.v18.n3.a4},
}

@article {Honda-Zhu-25,
    AUTHOR = {Honda, Shouhei and Zhu, Xingyu},
     TITLE = {A characterization of non-collapsed {${\rm RCD}(K, N)$} spaces
              via {E}instein tensors},
   JOURNAL = {Ann. Inst. Fourier (Grenoble)},
  FJOURNAL = {Universit\'e{} de Grenoble. Annales de l'Institut Fourier},
    VOLUME = {75},
      YEAR = {2025},
    NUMBER = {2},
     PAGES = {723--768},
      ISSN = {0373-0956,1777-5310},
   MRCLASS = {53C23 (53C21)},
  MRNUMBER = {4921364},
MRREVIEWER = {Sergio\ Zamora},
       DOI = {10.5802/aif.3652},
       URL = {https://doi.org/10.5802/aif.3652},
}

@article {Braun-22,
    AUTHOR = {Braun, Mathias},
     TITLE = {Heat flow on 1-forms under lower {R}icci bounds. {F}unctional
              inequalities, spectral theory, and heat kernel},
   JOURNAL = {J. Funct. Anal.},
  FJOURNAL = {Journal of Functional Analysis},
    VOLUME = {283},
      YEAR = {2022},
    NUMBER = {7},
     PAGES = {Paper No. 109599, 65},
      ISSN = {0022-1236,1096-0783},
   MRCLASS = {35K08 (35P15 58A14 58C40 58J35)},
  MRNUMBER = {4444737},
       DOI = {10.1016/j.jfa.2022.109599},
       URL = {https://doi.org/10.1016/j.jfa.2022.109599},
}

@article {Ambrosio_Honda_Portegies_Tewodrose_21,
    AUTHOR = {Ambrosio, Luigi and Honda, Shouhei and Portegies, Jacobus W.
              and Tewodrose, David},
     TITLE = {Embedding of {${\rm RCD}^{\ast}(K, N)$} spaces in {$L^2$} via
              eigenfunctions},
   JOURNAL = {J. Funct. Anal.},
  FJOURNAL = {Journal of Functional Analysis},
    VOLUME = {280},
      YEAR = {2021},
    NUMBER = {10},
     PAGES = {Paper No. 108968, 72},
      ISSN = {0022-1236,1096-0783},
   MRCLASS = {53C23 (58J35)},
  MRNUMBER = {4224838},
MRREVIEWER = {Daniele\ Semola},
       DOI = {10.1016/j.jfa.2021.108968},
       URL = {https://doi.org/10.1016/j.jfa.2021.108968},
}

@article {Hunsicker-Eugenie-05,
    AUTHOR = {Hunsicker, Eugenie and Mazzeo, Rafe},
     TITLE = {Harmonic forms on manifolds with edges},
   JOURNAL = {Int. Math. Res. Not.},
  FJOURNAL = {International Mathematics Research Notices},
      YEAR = {2005},
    NUMBER = {52},
     PAGES = {3229--3272},
      ISSN = {1073-7928,1687-0247},
   MRCLASS = {58J10 (35J70 58J40)},
  MRNUMBER = {2186793},
MRREVIEWER = {Elmar\ Schrohe},
       DOI = {10.1155/IMRN.2005.3229},
       URL = {https://doi.org/10.1155/IMRN.2005.3229},
}

@article {Hodge_on_Lip_mfds_Teleman_83,
    AUTHOR = {Teleman, Nicolae},
     TITLE = {The index of signature operators on {L}ipschitz manifolds},
   JOURNAL = {Inst. Hautes \'Etudes Sci. Publ. Math.},
  FJOURNAL = {Institut des Hautes \'Etudes Scientifiques. Publications
              Math\'ematiques},
    NUMBER = {58},
      YEAR = {1983},
     PAGES = {39--78},
      ISSN = {0073-8301,1618-1913},
   MRCLASS = {58G10 (58G12)},
  MRNUMBER = {720931},
MRREVIEWER = {J\'ozef\ Dodziuk},
       URL = {http://www.numdam.org/item?id=PMIHES_1983__58__39_0},
}

@article {Bruning_Lesch_92,
    AUTHOR = {Br\"uning, J. and Lesch, M.},
     TITLE = {Hilbert complexes},
   JOURNAL = {J. Funct. Anal.},
  FJOURNAL = {Journal of Functional Analysis},
    VOLUME = {108},
      YEAR = {1992},
    NUMBER = {1},
     PAGES = {88--132},
      ISSN = {0022-1236,1096-0783},
   MRCLASS = {58G05 (46M20 47A53 58A12 58G20)},
  MRNUMBER = {1174159},
MRREVIEWER = {J\"urgen\ Eichhorn},
       DOI = {10.1016/0022-1236(92)90147-B},
       URL = {https://doi.org/10.1016/0022-1236(92)90147-B},
}

@book {Kato-pert-lin-ops-66,
    AUTHOR = {Kato, Tosio},
     TITLE = {Perturbation theory for linear operators},
    SERIES = {Die Grundlehren der mathematischen Wissenschaften},
    VOLUME = {Band 132},
 PUBLISHER = {Springer-Verlag New York, Inc., New York},
      YEAR = {1966},
     PAGES = {xix+592},
   MRCLASS = {47.00 (47.48)},
  MRNUMBER = {203473},
MRREVIEWER = {L.\ de Branges},
}

@article {Gigli-NSDGATP-18,
    AUTHOR = {Gigli, Nicola},
     TITLE = {Nonsmooth differential geometry---an approach tailored for
              spaces with {R}icci curvature bounded from below},
   JOURNAL = {Mem. Amer. Math. Soc.},
  FJOURNAL = {Memoirs of the American Mathematical Society},
    VOLUME = {251},
      YEAR = {2018},
    NUMBER = {1196},
     PAGES = {v+161},
      ISSN = {0065-9266,1947-6221},
      ISBN = {978-1-4704-2765-8},
   MRCLASS = {49J52 (46E25 53C23)},
  MRNUMBER = {3756920},
MRREVIEWER = {Harish\ Seshadri},
       DOI = {10.1090/memo/1196},
       URL = {https://doi.org/10.1090/memo/1196},
}

@article{Gigli_Diff_structure_of_met_meaus_space_12,
author = {Gigli, Nicola},
year = {2015},
month = {05},
pages = {},
title = {On the differential structure of metric measure spaces and applications},
volume = {236},
journal = {Memoirs of the American Mathematical Society},
doi = {10.1090/memo/1113}
}

@book{Gilkley-95,
  title={Invariance Theory: The Heat Equation and the Atiyah-Singer Index Theorem},
  author={Gilkey, Peter B.},
  edition={2nd},
  year={1995},
  publisher={CRC Press},
  address={Boca Raton, FL}
}

@article{Cheng-1975,
  title={Eigenvalue comparison theorems and its geometric applications},
  author={Cheng, Shiu-Yuen},
  journal={Mathematische Zeitschrift},
  volume={143},
  number={3},
  pages={289--297},
  year={1975},
  publisher={Springer}
}

@article{Dodziuk-82,
  author  = {Dodziuk, Jozef},
  title   = {Eigenvalues of the Laplacian on forms},
  journal = {Proceedings of the American Mathematical Society},
  volume  = {85},
  number  = {3},
  pages   = {437--443},
  year    = {1982},
  doi     = {10.2307/2043863}
}

@article{Fries-Goffeng-Miranda,
   title={Reproving Friedlander’s inequality with the de Rham complex},
   volume={15},
   ISSN={1664-0403},
   url={http://dx.doi.org/10.4171/JST/582},
   DOI={10.4171/jst/582},
   number={4},
   journal={Journal of Spectral Theory},
   publisher={European Mathematical Society - EMS - Publishing House GmbH},
   author={Fries, Magnus and Goffeng, Magnus and Miranda, Germán},
   year={2025},
   month=Oct, pages={1593–1613} }

@book {Zhu-Thesis,
    AUTHOR = {Zhu, XingYu},
     TITLE = {Heat {K}ernel and {G}eometry of {M}etric {M}easure {S}paces
              {W}ith {R}icci {C}urvature {L}ower {B}ounds},
      NOTE = {Thesis (Ph.D.)--Georgia Institute of Technology},
 PUBLISHER = {ProQuest LLC, Ann Arbor, MI},
      YEAR = {2022},
     PAGES = {157},
   MRCLASS = {99-05},
  MRNUMBER = {5025714},
       URL ={https://gateway.proquest.com/openurl?url_ver=Z39.88-2004&rft_val_fmt=info:ofi/fmt:kev:mtx:dissertation&res_dat=xri:pqm&rft_dat=xri:pqdiss:32310162},
}

@incollection {Sullivan-79,
    AUTHOR = {Sullivan, Dennis},
     TITLE = {Hyperbolic geometry and homeomorphisms},
 BOOKTITLE = {Geometric topology ({P}roc. {G}eorgia {T}opology {C}onf.,
              {A}thens, {G}a., 1977)},
     PAGES = {543--555},
 PUBLISHER = {Academic Press, New York-London},
      YEAR = {1979},
      ISBN = {0-12-158860-2},
   MRCLASS = {57N99 (30C60 57Q25 57R15 58A12 58G10)},
  MRNUMBER = {537749},
MRREVIEWER = {Christopher\ W.\ Stark},
}

@article {Mondino-Honda-26,
    AUTHOR = {Honda, Shouhei and Mondino, Andrea},
     TITLE = {Gap phenomena under curvature restrictions},
   JOURNAL = {Indag. Math. (N.S.)},
  FJOURNAL = {Koninklijke Nederlandse Akademie van Wetenschappen.
              Indagationes Mathematicae. New Series},
    VOLUME = {37},
      YEAR = {2026},
    NUMBER = {3},
     PAGES = {744--763},
      ISSN = {0019-3577,1872-6100},
   MRCLASS = {53C21 (58J50)},
  MRNUMBER = {5063894},
       DOI = {10.1016/j.indag.2025.03.008},
       URL = {https://doi.org/10.1016/j.indag.2025.03.008},
}

@article {Harvey_Searle_orientation_17,
    AUTHOR = {Harvey, John and Searle, Catherine},
     TITLE = {Orientation and symmetries of {A}lexandrov spaces with
              applications in positive curvature},
   JOURNAL = {J. Geom. Anal.},
  FJOURNAL = {Journal of Geometric Analysis},
    VOLUME = {27},
      YEAR = {2017},
    NUMBER = {2},
     PAGES = {1636--1666},
      ISSN = {1050-6926,1559-002X},
   MRCLASS = {53C23 (53C20 57S25)},
  MRNUMBER = {3625167},
MRREVIEWER = {Fernando\ Galaz-Garc\'{\i}a},
       DOI = {10.1007/s12220-016-9734-7},
       URL = {https://doi.org/10.1007/s12220-016-9734-7},
}

@book{Friedman-20,
  author    = {Greg Friedman},
  title     = {Singular Intersection Homology},
  publisher = {Cambridge University Press},
  year      = {2020},
  doi       = {10.1017/9781316584446}
}

@incollection {Kapovitch-07,
    AUTHOR = {Kapovitch, Vitali},
     TITLE = {Perelman's stability theorem},
 BOOKTITLE = {Surveys in differential geometry. {V}ol. {XI}},
    SERIES = {Surv. Differ. Geom.},
    VOLUME = {11},
     PAGES = {103--136},
 PUBLISHER = {Int. Press, Somerville, MA},
      YEAR = {2007},
      ISBN = {978-1-57146-117-9},
   MRCLASS = {53C23 (53C20 53C21)},
  MRNUMBER = {2408265},
MRREVIEWER = {Yu\ Ding},
       DOI = {10.4310/SDG.2006.v11.n1.a5},
       URL = {https://doi.org/10.4310/SDG.2006.v11.n1.a5},
}

@incollection {Cheeger-80,
    AUTHOR = {Cheeger, Jeff},
     TITLE = {On the {H}odge theory of {R}iemannian pseudomanifolds},
 BOOKTITLE = {Geometry of the {L}aplace operator ({P}roc. {S}ympos. {P}ure
              {M}ath., {U}niv. {H}awaii, {H}onolulu, {H}awaii, 1979)},
    SERIES = {Proc. Sympos. Pure Math.},
    VOLUME = {XXXVI},
     PAGES = {91--146},
 PUBLISHER = {Amer. Math. Soc., Providence, RI},
      YEAR = {1980},
      ISBN = {0-8218-1439-7},
   MRCLASS = {58G05 (58A14 58G10 58G11)},
  MRNUMBER = {573430},
MRREVIEWER = {J\'ozef\ Dodziuk},
}

@article {Albin-Leichtnam-Mazzeo-Piazza-18,
    AUTHOR = {Albin, Pierre and Leichtnam, Eric and Mazzeo, Rafe and Piazza,
              Paolo},
     TITLE = {Hodge theory on {C}heeger spaces},
   JOURNAL = {J. Reine Angew. Math.},
  FJOURNAL = {Journal f\"ur die Reine und Angewandte Mathematik. [Crelle's
              Journal]},
    VOLUME = {744},
      YEAR = {2018},
     PAGES = {29--102},
      ISSN = {0075-4102,1435-5345},
   MRCLASS = {58A14},
  MRNUMBER = {3871440},
MRREVIEWER = {Jes\'us\ A.\ \'Alvarez L\'opez},
       DOI = {10.1515/crelle-2015-0095},
       URL = {https://doi.org/10.1515/crelle-2015-0095},
}

@article {Gaffney-54,
    AUTHOR = {Gaffney, Matthew P.},
     TITLE = {A special {S}tokes's theorem for complete {R}iemannian
              manifolds},
   JOURNAL = {Ann. of Math. (2)},
  FJOURNAL = {Annals of Mathematics. Second Series},
    VOLUME = {60},
      YEAR = {1954},
     PAGES = {140--145},
      ISSN = {0003-486X},
   MRCLASS = {53.0X},
  MRNUMBER = {62490},
MRREVIEWER = {W.\ V. D. Hodge},
       DOI = {10.2307/1969703},
       URL = {https://doi.org/10.2307/1969703},
}

@unpublished{Mohammad-Alattar,
    author = {Mohammad Alattar},
    title = {Deformations of {Lipschitz Homeomorphisms II},
             Controlling {Lipschitz} Constants and Stability},
    year = {2026},
    note = {Preprint},
}

@article {Goresky+MacPherson_90,
    AUTHOR = {Goresky, Mark and MacPherson, Robert},
     TITLE = {Intersection homology theory},
   JOURNAL = {Topology},
  FJOURNAL = {Topology. An International Journal of Mathematics},
    VOLUME = {19},
      YEAR = {1980},
    NUMBER = {2},
     PAGES = {135--162},
      ISSN = {0040-9383},
   MRCLASS = {57N65 (55N45)},
  MRNUMBER = {572580},
MRREVIEWER = {Laurence\ R.\ Taylor},
       DOI = {10.1016/0040-9383(80)90003-8},
       URL = {https://doi.org/10.1016/0040-9383(80)90003-8},
}

@article {Qian-Zhang-Zhu-13,
    AUTHOR = {Qian, Zhongmin and Zhang, Hui-Chun and Zhu, Xi-Ping},
     TITLE = {Sharp spectral gap and {L}i-{Y}au's estimate on {A}lexandrov
              spaces},
   JOURNAL = {Math. Z.},
  FJOURNAL = {Mathematische Zeitschrift},
    VOLUME = {273},
      YEAR = {2013},
    NUMBER = {3-4},
     PAGES = {1175--1195},
      ISSN = {0025-5874,1432-1823},
   MRCLASS = {58J50 (35P15 53C21 53C23)},
  MRNUMBER = {3030695},
MRREVIEWER = {Harish\ Seshadri},
       DOI = {10.1007/s00209-012-1049-1},
       URL = {https://doi.org/10.1007/s00209-012-1049-1},
}

@article {Honda-Mondino-25,
    AUTHOR = {Honda, Shouhei and Mondino, Andrea},
     TITLE = {Poincar\'e{} inequality for one-forms on four manifolds with
              bounded {R}icci curvature},
   JOURNAL = {Arch. Math. (Basel)},
  FJOURNAL = {Archiv der Mathematik},
    VOLUME = {124},
      YEAR = {2025},
    NUMBER = {4},
     PAGES = {449--455},
      ISSN = {0003-889X,1420-8938},
   MRCLASS = {53C21 (58A10)},
  MRNUMBER = {4878953},
MRREVIEWER = {Ovidiu\ Munteanu},
       DOI = {10.1007/s00013-024-02091-w},
       URL = {https://doi.org/10.1007/s00013-024-02091-w},
}

@article {Colbois-Courtois-90,
    AUTHOR = {Colbois, Bruno and Courtois, Gilles},
     TITLE = {A note on the first nonzero eigenvalue of the {L}aplacian
              acting on {$p$}-forms},
   JOURNAL = {Manuscripta Math.},
  FJOURNAL = {Manuscripta Mathematica},
    VOLUME = {68},
      YEAR = {1990},
    NUMBER = {2},
     PAGES = {143--160},
      ISSN = {0025-2611,1432-1785},
   MRCLASS = {58G25 (53C21)},
  MRNUMBER = {1063223},
MRREVIEWER = {Yi\ Bing\ Shen},
       DOI = {10.1007/BF02568757},
       URL = {https://doi.org/10.1007/BF02568757},
}

@article {Colette-Takahashi-25,
    AUTHOR = {Ann\'e, Colette and Takahashi, Junya},
     TITLE = {Small eigenvalues of the {H}odge-{L}aplacian with sectional
              curvature bounded below},
   JOURNAL = {Ann. Global Anal. Geom.},
  FJOURNAL = {Annals of Global Analysis and Geometry},
    VOLUME = {68},
      YEAR = {2025},
    NUMBER = {1},
     PAGES = {Paper No. 1, 15},
      ISSN = {0232-704X,1572-9060},
   MRCLASS = {58J50 (35P15 53C21 58C40)},
  MRNUMBER = {4922831},
MRREVIEWER = {J\'ozef\ Dodziuk},
       DOI = {10.1007/s10455-025-10005-4},
       URL = {https://doi.org/10.1007/s10455-025-10005-4},
}

@book{Gromov-precompactness-81,
  author    = {Gromov, Mikhael},
  title     = {Structures m{\'e}triques pour les vari{\'e}t{\'e}s riemanniennes},
  editor    = {Lafontaine, Jacques and Pansu, Pierre},
  year      = {1981},
  publisher = {CEDIC / Fernand Nathan},
  address   = {Paris},
  series    = {Textes Math{\'e}matiques},
  volume    = {1},
  isbn      = {2-7124-0714-8}
}

@article {Gallot-83,
    AUTHOR = {Gallot, Sylvestre},
     TITLE = {In\'egalit\'es isop\'erim\'etriques, courbure de {R}icci et
              invariants g\'eom\'etriques. {II}},
   JOURNAL = {C. R. Acad. Sci. Paris S\'er. I Math.},
  FJOURNAL = {Comptes Rendus des S\'eances de l'Acad\'emie des Sciences.
              S\'erie I. Math\'ematique},
    VOLUME = {296},
      YEAR = {1983},
    NUMBER = {8},
     PAGES = {365--368},
      ISSN = {0249-6291},
   MRCLASS = {53C20 (53C65 58G30)},
  MRNUMBER = {699164},
}

@misc{Lebedeva2026,
  author        = {Lebedeva, Nina},
  title         = {Compactness and bi-Lipschitz
                   stability of Alexandrov spaces},
  year          = {2026},
  eprint        = {2612.29362},
  archivePrefix = {arXiv},
  primaryClass  = {math.DG}
}
\end{document}